\documentclass[11pt,reqno]{amsart}
\makeatletter
\def\l@subsection{\@tocline{2}{0pt}{2.5pc}{5pc}{}}
\makeatother

\usepackage[margin=1in]{geometry}
\usepackage{amssymb,mathtools}
\usepackage[T1]{fontenc}
\IfFileExists{newtx.sty}{\usepackage{newtx}}{\usepackage{txfonts}}
\usepackage{microtype}
\usepackage[hidelinks]{hyperref}
\hypersetup{
  pdftitle={A Bernstein theorem for Willmore graphs},
  pdfauthor={Jingyi Chen, Tobias Lamm, Yuxiang Li, Yunqing Wu},
  pdfsubject={Complete Willmore immersions, entire graphs and interior curvature estimates}
}

\newtheorem{theorem}{Theorem}[section]
\newtheorem{lemma}[theorem]{Lemma}
\newtheorem{proposition}[theorem]{Proposition}
\newtheorem{corollary}[theorem]{Corollary}
\theoremstyle{definition}
\newtheorem*{remark}{Remark}
\numberwithin{equation}{section}

\makeatletter
\renewenvironment{proof}[1][\proofname]{\par
  \pushQED{\qed}%
  \normalfont \topsep6\p@\@plus6\p@\relax
  \trivlist
  \item[\hskip\labelsep\bfseries #1\@addpunct{.}]\ignorespaces
}{%
  \popQED\endtrivlist\@endpefalse
}
\makeatother

\DeclareMathOperator{\diver}{div}
\DeclareMathOperator{\tr}{tr}
\DeclareMathOperator{\sgn}{sgn}
\DeclareMathOperator{\supp}{supp}
\newcommand{\R}{\mathbb R}
\newcommand{\J}{\mathcal F}

\allowdisplaybreaks[1]
\title[A Bernstein theorem for Willmore graphs]
{A Bernstein theorem for Willmore graphs}
\author[J. Chen]{Jingyi Chen}
\address{Department of Mathematics, The University of British Columbia,
Vancouver, Canada}
\email{jychen@math.ubc.ca}
\author[T. Lamm]{Tobias Lamm}
\address{Institute for Analysis, Karlsruhe Institute of Technology (KIT),
Englerstra\ss e 2, 76131 Karlsruhe, Germany}
\email{tobias.lamm@kit.edu}
\author[Y. Li]{Yuxiang Li}
\address{Department of Mathematics, Tsinghua University, Beijing, China}
\email{liyuxiang@mail.tsinghua.edu.cn}
\author[Y. Wu]{Yunqing Wu}
\address{The Institute of Geometry and Physics, University of Science
and Technology of China, Hefei, China}
\email{yqwu19@ustc.edu.cn}

\thanks{Chen is partially supported by NSERC Discovery Grant GR010074.
Li is partially supported by NSFC, Grant No. 12141103.}
\date{}

\begin{document}

\begin{abstract}
Every smooth entire Willmore graph in $\R^3$ with bounded slope is a
plane. We prove an interior Hessian estimate which depends only on
the slope and the radius of the disk. In particular we need no bound
on the Willmore energy. For an entire graph of arbitrary slope we
estimate the flux of the translation field across the zero set of
the mean curvature $H$. Unless the graph is a plane, the integral of
$H^2$ over $D\cap\{R<|X|<2R\}$ grows at least linearly in $R$ for
every nodal domain $D$ of $H$. We prove planarity if $H_+$, $H_-$
or the trace-free second fundamental form belongs to $L^p$ for some
$2\le p\le2+\sqrt2$.
A complete connected oriented Willmore immersion
in $\R^3$ without boundary is planar if its Gauss image lies in a
closed hemisphere and its trace-free second fundamental form is
square integrable.
\end{abstract}
\maketitle

\section{Introduction}

Bernstein \cite{Bernstein} proved that every minimal graph over the
whole plane is a plane. One proof uses the curvature
estimate of Heinz \cite{Heinz52}. If a graph is minimal over a disk
of radius $R$, both principal curvatures at the point above the
center are bounded in absolute value by $C/R$. On an entire graph
we may center the disk at any point and let $R$ tend to infinity.
For another elementary proof see Nitsche \cite{N}.

Minimal surfaces are stationary for area. Willmore surfaces are
stationary for the bending energy
\[
 \mathcal W(X)=\tfrac14\int_\Sigma H^2\,d\mu_g ,
\]
where $H=\kappa_1+\kappa_2$ is the sum of the principal curvatures
and $d\mu_g$ is the area element. We impose stationarity on each
relatively compact open set under variations supported in its
interior, allowing infinite total energy. Since $H=0$ on a minimal
surface, every minimal surface is Willmore.

\smallskip
\noindent\emph{Must every smooth entire Willmore graph in $\R^3$
be a plane?}\par
\smallskip

The first two authors \cite{CL} proved this under the assumption
that the second fundamental form $A$ is square integrable. They
asked whether finite Willmore energy suffices. Luo and Sun
\cite{LS} answered this question affirmatively. The first and
third authors \cite{CLi} settled the radially symmetric case
without any integrability assumption.

We prove that a bound on the slope alone suffices. For a general
graph such a bound gives no control of the curvature. For instance,
$u_k(x)=k^{-1}\cos(kx_1)$ satisfies $|Du_k|\le1$ and
$|D^2u_k(0)|=k$. For Willmore graphs we obtain the following
interior estimate.

\begin{theorem}\label{thm:interior}
Let $u\in C^\infty(B_R(x_0))$, $B_R(x_0)\subset\R^2$, have a
Willmore graph. If $|Du|\le M$ on $B_R(x_0)$, then
\[
 R\sup_{B_{R/2}(x_0)}|D^2u|\le C(M).
\]
In particular every smooth entire Willmore graph with bounded slope
is a plane.
\end{theorem}

There is no smallness assumption on $M$ and no bound on the energy
is required. For the entire case it suffices to bound the slope
uniformly on a sequence of annuli $R_j<|x|<2R_j$, $R_j\to\infty$
(Corollary~\ref{cor:thin-annuli}).

The question for arbitrary slope remains open. By the theorem of
Luo and Sun, a nonplanar example would have infinite Willmore
energy. Our second result tells us where this energy must occur.

On a nonplanar entire Willmore graph the mean curvature takes
both signs (Lemma~\ref{lem:zero}). We call each connected component
of $\{H>0\}$ or $\{H<0\}$ a \emph{nodal domain} of $H$. Even on
a single nodal domain the Willmore energy between the spheres of
radii $R$ and $2R$ must grow at least linearly in $R$.

We identify the graph $\Sigma$ with the image of $X(x)=(x,u(x))$
and write $D$ for differentiation in the base and $g$ for the
induced metric. We take the upward unit
normal $\boldsymbol{\nu}$ and denote its vertical component by
$w=\langle\boldsymbol{\nu},e_3\rangle=(1+|Du|^2)^{-1/2}$. Put
\[
 \rho=|X|,\qquad \Sigma_R=\{\rho<R\},\qquad
 \mathcal A_R=\{R<\rho<2R\}.
\]
We denote the area of $\Sigma_R$ by $|\Sigma_R|$, write
$s_\pm=\max\{\pm s,0\}$ and identify the signs $\pm$ with $\pm1$
in products.

\begin{theorem}[Curvature growth on a nodal domain]\label{thm:annular-mean}
Let $\Sigma$ be a nonplanar smooth entire Willmore graph in $\R^3$.
For each nodal domain $D$ of $H$ we have
\[
 \liminf_{R\to\infty}\frac1R\int_{\mathcal A_R\cap D}H^2\,d\mu_g
 \ge \int_{\partial D\cap\{|\nabla_gH|_g>0\}}
           w|\nabla_gH|_g\,ds_g>0 ,
\]
where $ds_g$ denotes arclength. There is a $c_D>0$ such that
for all sufficiently large $R$,
\[
 \int_{\mathcal A_R\cap D}H^2\,d\mu_g
 \ge c_D\,\frac{R^2}{1+\operatorname{osc}_{\mathcal A_R\cap D}u}.
\]
If $\sigma H>0$ in $D$, there are $b\in\R$ and $c>0$ such that
for all sufficiently large $R$,
\[
 \int_{\mathcal A_R\cap D\cap\{\sigma u<b\}}H^2\,d\mu_g
 \ge c\,\frac{R^2}{1+\sup_{\Sigma_{2R}}(\sigma u)_-}.
\]
\end{theorem}

In particular every nodal domain is unbounded. If the oscillation
of $u$ on $\mathcal A_R\cap D$ stays bounded, the lower bound is
quadratic in $R$. We also obtain a criterion involving only the
height. On a nonplanar graph there are $a<b$ such that
\[
 \min_{|x|=R}u(x)<a<b<\max_{|x|=R}u(x)
\]
for all sufficiently large $R$ (Corollary~\ref{cor:height}).
Thus $\liminf_{R\to\infty}\operatorname{osc}_{\partial B_R}u=0$
implies that $u$ is constant. We do not know whether the two
growth conditions $|u(x)|=O(1+|x|)$ and $|\Sigma_R|=O(R^2)$
already imply that the graph is a plane.

In the theorem of Luo and Sun we can now integrate $H^2$ over
just one of the sets $\{H>0\}$ and $\{H<0\}$. Indeed, on a
nonplanar graph each of these integrals is infinite by
Theorem~\ref{thm:annular-mean}. Our third result allows larger
exponents and also applies to the difference of the principal
curvatures. Recall that the trace-free second fundamental form
$A^\circ=A-\tfrac12Hg$ satisfies
$2|A^\circ|_g^2=(\kappa_1-\kappa_2)^2$.

\begin{theorem}\label{thm:integrability}
Let $\Sigma$ be a smooth entire Willmore graph in $\R^3$.
If for some $2\le p\le2+\sqrt2$ one of the functions
\[
 H_+,\qquad H_-,\qquad |A^\circ|_g
\]
belongs to $L^p(\Sigma,d\mu_g)$, then $\Sigma$ is a plane.
Under the additional assumption $|\Sigma_R|=O(R^2)$ the conclusion
holds for $2\le p\le4$.
\end{theorem}

There is a related criterion in terms of curvature decay. The
third author and Yin \cite[Theorem~1.1 and Corollary~1.3]{LY}
proved that a connected properly embedded Willmore surface with
one end has $A\in L^2$ if $\limsup_{\rho\to\infty}\rho|A|_g$ is
sufficiently small. For entire graphs we obtain planarity as soon
as $\rho|A|_g$ is bounded near infinity. In fact it suffices that
$H_\sigma=o(\rho^{-2/3})$ for one sign
(Corollary~\ref{cor:mean-decay}).

For complete conformal Willmore immersions of $\mathbb C$ with $A\in L^2$, the
third author \cite{Li} proved planarity for $C^1_{\rm loc}$ limits
of embeddings on disks exhausting $\mathbb C$. The fourth author
\cite[Theorem~1.3]{Wu} proved planarity for complete Willmore
embeddings of the plane with nonnegative Gauss curvature whose
normals lie in a spherical cap of radius less than $\pi/2$.
For graphs the cap condition about $e_3$ is precisely the slope
bound in Theorem~\ref{thm:interior}. We show that the cap condition
alone suffices for complete connected oriented Willmore immersions
without boundary (Theorem~\ref{thm:gauss-rigidity}(i)).

If the Gauss image lies in an open hemisphere, the surface is
locally a graph over the equatorial plane. The first estimate in
Theorem~\ref{thm:annular-mean} still holds if we measure distances
on the surface. When $A^\circ\in L^2$, even a closed hemisphere
suffices for planarity.

\begin{theorem}[Complete Willmore immersions]\label{thm:immersions}
Let $X\colon\Sigma^2\to\R^3$ be a smooth Willmore immersion of a
connected oriented surface without boundary. Suppose that the
induced metric $g$ is complete. Fix a unit vector $e$ and put $w=\langle\boldsymbol{\nu},e\rangle$.
\begin{enumerate}
\item[(i)] Suppose $w>0$ and $X(\Sigma)$ is nonplanar. Then $H$
changes sign. For every $p_0\in\Sigma$ and every nodal domain $D$
of $H$ we have, with $r=d_g(p_0,\cdot)$,
\[
 \liminf_{R\to\infty}\frac1R\int_{D\cap\{R<r<2R\}}H^2\,d\mu_g
 \ge \int_{\partial D\cap\{|\nabla_gH|_g>0\}}
           w|\nabla_gH|_g\,ds_g>0 .
\]
\item[(ii)] If $w>0$ and $A^\circ\in L^p(\Sigma,d\mu_g)$ for some
$2\le p\le3$, then $X$ is an embedding onto a plane.
\item[(iii)] If $w\ge0$ and $A^\circ\in L^2(\Sigma,d\mu_g)$, the
same conclusion holds.
\end{enumerate}
\end{theorem}

\smallskip
\noindent\textbf{Outline of the proofs.}
The Willmore equation is of fourth order in $u$, but of second
order in $H$. For a smooth oriented immersion $X\colon\Sigma^2\to\R^3$
with $H=\tr_g A$ and Gauss curvature $K=\kappa_1\kappa_2$ it reads
\begin{equation}\label{eq:geometric}
 \Delta_g H+|A^\circ|_g^2H=\Delta_g H+\tfrac12H^3-2HK=0 .
\end{equation}
If $H$ has one sign, the strong minimum principle gives $H\equiv0$
or $|H|>0$. The latter is impossible on an entire graph by
\cite[Theorem~A.4]{LM}. We give a short proof in
Section~\ref{sec:equation}.

Our starting point when $H$ changes sign is the translation
conservation law \cite{Ber,Riv}. On a graph the function $q=w+uH/2$
solves the same linear equation as $H$. Hence
\[
 T=q\nabla_g H-H\nabla_g q,\qquad \operatorname{div}_g T=0 .
\]
Across every regular arc of $\{H=0\}$ the flux density towards
$\{H>0\}$ is $w|\nabla_gH|_g$. Since $w>0$, the contributions from
different arcs cannot cancel. In Section~\ref{sec:equation} we
derive the flux identity separately for each nodal domain.

In Section~\ref{sec:hessian} the slope bound keeps $w$ away from
zero, but gives no direct control of the potential $|A^\circ|_g^2$
in \eqref{eq:geometric}. We first bound the Hessian in terms of
the measure $\mu$ obtained by projecting $2|\nabla_gH|_g\,ds_g$
from the regular nodal set onto the base. More precisely,
\[
 \sup_{B_{R/2}}|D^2u|\le C(M)\bigl(R^{-1}+\mu(B_R)\bigr).
\]
If this failed, rescaling at points of large Hessian would give
a nonplanar entire Willmore graph with $\mu=0$. Its mean curvature
would have one sign, a contradiction.

Conversely, integration by parts in the flux identity on the unit
disk bounds a weighted mass $I$ of $\mu$ in terms of the squared
$L^2$ norm of the localized Hessian. Applying the preceding
inequality on smaller disks gives a weak $L^3$ estimate for the
localized Hessian in terms of the same $I$. We can then absorb
the contribution of large values to the $L^2$ integral and obtain
$I\le C(M)$. This proves Theorem~\ref{thm:interior}.

Without a slope bound, $w$ may tend to zero. In
Section~\ref{sec:rigidity} we write $T=-H^2\nabla_g(q/H)$ on each
nodal domain. Although the quotient is singular at the boundary,
we recover the boundary flux as a limit of integrals over the
interior. Completing the square then bounds the flux in terms of
the integral of $H^2$ far out in the same domain. Thus even a
single regular nodal arc forces energy growth at infinity.
Moreover, $2q/H=u+2w/H$ is the height of the center of the sphere
tangent to the graph with the same mean curvature. Restricting
this height gives the last estimate in Theorem~\ref{thm:annular-mean}.

In Section~\ref{sec:integrability} we estimate the area of the
graph in a slab by integrating the divergence of its vertically
extended unit normal. Integrating above or below the graph, we
can retain just the prescribed sign of $H$ in the area bound.
H\"older's inequality then gives the assertions for $H_\pm$ in
Theorem~\ref{thm:integrability}. For $A^\circ$ we use an intrinsic
area estimate when $2\le p\le3$. For $3<p<\infty$ we control the
full second fundamental form in $L^p$ by its trace-free part,
using the fact that the Gauss map of a graph omits the lower
hemisphere (Proposition~\ref{prop:trace-lp}).

One difficulty remains in the closed hemisphere case. The flux
may vanish on every nodal arc. In the proof of
Theorem~\ref{thm:immersions}(iii) we show that in this case the arcs
map to straight lines with a common normal. Taking this normal as the
translation direction restores the strict sign of the flux.

\smallskip
\noindent\textbf{Use of AI.}
Building on their earlier work on Willmore graphs, the
authors used OpenAI's ChatGPT to explore proof strategies and
extensions, check calculations, and assist in drafting and revising
parts of the manuscript.
The authors are responsible for verifying the arguments and
references and
take full responsibility for the final text.

\section{Intrinsic identities and the nodal measure}\label{sec:equation}

\subsection{The translation conservation law}
We retain the notation of the Introduction and work on $\Sigma$,
which has no boundary. We allow self-intersections and use the convention
$D_Y\boldsymbol{\nu}=-dX(SY)$, with $g(SY,Z)=A(Y,Z)$.
Set $S^\circ=S-(H/2)\operatorname{Id}$. Then
\[
|A^\circ|_g^2=|A|_g^2-\frac12H^2
=\frac12H^2-2K=\frac12(\kappa_1-\kappa_2)^2\ge0.
\]
We set $\sgn(0)=0$ and sum over repeated coordinate indices, which
range over $1,2$.

For a fixed unit vector $e\in\R^3$, define
\[
z=\langle X,e\rangle,\qquad w=\langle\boldsymbol{\nu},e\rangle.
\]
Since $dX(\nabla_gz)=e-w\boldsymbol{\nu}$, the Gauss and Weingarten
equations give
\[
\nabla_g^2z(Y,Z)=wA(Y,Z),\qquad
\Delta_gz=Hw,\qquad \nabla_gw=-S\nabla_gz.
\]
Taking the divergence of the last identity and using
$\operatorname{div}_gS=\nabla_gH$ yields
\begin{equation}\label{eq:angle-laplacian}
\begin{split}
\Delta_gw
&=-\langle\operatorname{div}_gS,\nabla_gz\rangle_g
  -\langle A,\nabla_g^2z\rangle_g\\
&=-\langle\nabla_gH,\nabla_gz\rangle_g-|A|_g^2w.
\end{split}
\end{equation}
With $\Delta_g=\operatorname{div}_g\nabla_g$, the Willmore equation
\eqref{eq:geometric} is $LH=0$, where $L=\Delta_g+|A^\circ|_g^2$.

\begin{lemma}[The conserved translation field]\label{lem:geometric-current}
Let $X$ be a smooth oriented Willmore immersion. For every $c\in\R$,
the function $q_c=w+(z-c)H/2$ satisfies $Lq_c=0$. The field
\begin{equation}\label{eq:intrinsic-current}
T=q_c\nabla_gH-H\nabla_gq_c
  =w\nabla_gH+HS^\circ\nabla_gz
\end{equation}
is independent of $c$ and satisfies $\operatorname{div}_gT=0$.
\end{lemma}

\begin{proof}
Since $\Delta_g z=Hw$, \eqref{eq:angle-laplacian} gives
\[
 Lw=-\langle\nabla_gH,\nabla_gz\rangle_g-\tfrac12 H\Delta_g z.
\]
Both terms cancel in the product rule for $Lq_c$. On any smooth immersion,
\[
 Lq_c=\tfrac12(z-c)LH,\qquad
 \nabla_gq_c=-S^\circ\nabla_gz+\tfrac12(z-c)\nabla_gH .
\]
This gives \eqref{eq:intrinsic-current} and
\begin{equation}\label{eq:current-residual}
 \operatorname{div}_g T=q_cLH-HLq_c=wLH .
\end{equation}
Both conclusions follow for $LH=0$.
\end{proof}

With $\vec H=\tfrac12H\boldsymbol{\nu}$, Bernard's translation field
\cite[p.~223, (2.3)--(2.4)]{Ber} satisfies
\[
\vec T^{\,j}=-\tfrac12\bigl((\nabla^jH)\boldsymbol{\nu}
                 +H(A^\circ)^{jk}\partial_kX\bigr),\qquad
\nabla_j\vec T^{\,j}=-\tfrac12(LH)\boldsymbol{\nu}.
\]
Thus $T^j=-2\langle\vec T^{\,j},e\rangle$. The function $q_c$ is
the $e$-component of $\boldsymbol{\nu}+H(X-ce)/2$.
For the conformal Bernstein argument see Rigoli and Salavessa
\cite{RS} and Bergner and Jakob \cite{BJ}. For other conservation
laws see \cite{Riv,LaMR}.

\subsection{The nodal measure and a divergence identity}
Write $Z_*=\{H=0,\,\nabla_gH\ne0\}$ and let $ds_g$ denote arclength.
Sogge and Zelditch \cite[Proposition~1, (4)]{SZ} proved the
corresponding nodal identity for eigenfunctions of the Laplacian.
We give the local argument for $L$, keeping the contribution from
one side of each nodal arc.

\begin{lemma}\label{lem:measure}
Let $X$ be a smooth oriented Willmore immersion. For $\sigma=\pm1$,
put $\Omega_\sigma=\{\sigma H>0\}$ and let $D$ be any union of
connected components of $\Omega_\sigma$. Put $h_D=|H|\mathbf1_D$. Then in distributions
\begin{equation}\label{eq:nodal-green}
 \mathfrak m_D:=(Lh_D)\,d\mu_g
   =|\nabla_gH|_g\,ds_g\big|_{\partial D\cap Z_*}.
\end{equation}
In particular $\mathfrak m=(L|H|)\,d\mu_g$ is a nonnegative Radon
measure and
\[
 \mathfrak m=2\mathfrak m_{\Omega_+}=2\mathfrak m_{\Omega_-}
 =2|\nabla_gH|_g\,ds_g\big|_{Z_*}.
\]
On each connected component where $H\not\equiv0$ its support is
$\{H=0\}$. On a connected open set it vanishes precisely when $H$
has one sign. For the field $T$ of Lemma~\ref{lem:geometric-current},
\begin{equation}\label{eq:surface-signed}
 \operatorname{div}_g(\sigma\mathbf1_D T)\,d\mu_g=w\,d\mathfrak m_D,
 \qquad
 \operatorname{div}_g(\sgn(H)T)\,d\mu_g=w\,d\mathfrak m .
\end{equation}
If $H$ has one sign outside a compact set, then
\begin{equation}\label{eq:normal-nodal}
 \int_\Sigma \boldsymbol{\nu}\,d\mathfrak m=0 .
\end{equation}
\end{lemma}
\begin{proof}
On a component where $H\equiv0$ all the measures vanish.
On every other component Cheng's theorem \cite[Theorem~2.5]{Cheng}
applies to $LH=0$ since $g$ and $|A^\circ|_g^2$ are smooth.
The critical zeros are isolated. At a zero of order $k$ there
are $2k$ half-arcs meeting at equal angles, with alternating signs
in the sectors, since the leading term in conformal coordinates
is a homogeneous harmonic polynomial of degree $k$.

Since $H=0$ on $\partial D$, the extension $h_D$ is locally Lipschitz.
At a regular boundary point its outward conormal derivative from $D$
is $-|\nabla_g H|_g$. For $\varphi\in C_c^\infty(\Sigma)$ we thus get
\[
 \int_D\bigl(|A^\circ|_g^2|H|\varphi-
       \langle\nabla_g|H|,\nabla_g\varphi\rangle_g\bigr)\,d\mu_g
 =\int_{\partial D\cap Z_*}\varphi\,|\nabla_gH|_g\,ds_g .
\]
To justify the integration by parts, remove disks of radius $\delta$ about the finitely many
critical zeros in $\supp\varphi$, choosing the circles transverse to
the nodal arcs.
The integrals over the new boundary circles are $O(\delta^2)$
since $|\nabla_g H|_g=O(\delta)$ there. The nodal arcs have locally
finite length. Letting $\delta\downarrow0$ proves \eqref{eq:nodal-green}.
Each regular arc bounds both signs and each critical zero is a limit
of regular zeros. This proves the assertions about $\mathfrak m$.

We have $\nabla_gh_D=\sigma\mathbf1_D\nabla_gH$ almost everywhere.
For any smooth solution $Lq=0$ the product rule in distributions gives
\[
 \operatorname{div}_g(q\nabla_gh_D-h_D\nabla_gq)\,d\mu_g
   =q\,d\mathfrak m_D .
\]
Take $q=q_c$, which equals $w$ on $\partial D$, and then add the
identities for $\Omega_+$ and $\Omega_-$. This proves
\eqref{eq:surface-signed}. If $\sigma H\le0$ off a compact set,
test the identity for $\Omega_\sigma$ with a cutoff equal to one
near its closure. We get $\int w\,d\mathfrak m=0$ for every direction
$e$, proving \eqref{eq:normal-nodal}.
\end{proof}

\subsection{Formulas for graphs and ellipticity}\label{subsec:graphical-identities}
For $X(x)=(x,u(x))$ on an open set $\Omega\subset\R^2$, take the
upward normal and $e=e_3$. We use Frobenius matrix norms and write
$B_R=B_R(0)$, $u_i=\partial_i u$, $u_{ij}=\partial_i\partial_j u$.
Constants $C(M)$ depend only on the slope bound $M$.
With $v=\sqrt{1+|Du|^2}$,
\[
\boldsymbol{\nu}=\frac{(-Du,1)}v,\quad w=v^{-1},\quad z=u,\quad
g=I+Du\otimes Du,\quad g^{-1}=I-\frac{Du\otimes Du}{v^2},
\]
\[
A=\frac{D^2u}{v},\qquad d\mu_g=v\,dx,\qquad
H=\diver(Du/v)=v^{-1}g^{ij}u_{ij},\qquad
K=\frac{\det D^2u}{v^4}.
\]
Identifying scalar fields with their pullbacks under $X$,
\[
\nabla_g f=g^{ij}\partial_j f\,\partial_iX,
\qquad \Delta_gf=\frac1v\diver(vg^{-1}Df).
\]
Since $|A|_g=v^{-1}|g^{-1/2}D^2u\,g^{-1/2}|\le v^{-1}|D^2u|$,
\begin{equation}\label{eq:potential}
|H|^2\le2v^{-2}|D^2u|^2,\qquad
0\le|A^\circ|_g^2\le v^{-2}|D^2u|^2.
\end{equation}
If $|Du|\le M$, the eigenvalues $1,v^2$ of $g$ give
\[
(1+M^2)^{-3/2}|D^2u|\le |A|_g\le |D^2u|
\]
and the ellipticity bounds
\begin{equation}\label{eq:ellipticity}
(1+M^2)^{-1/2}I\le vg^{-1}\le\sqrt{1+M^2}I,\qquad
(1+M^2)^{-3/2}I\le v^{-1}g^{-1}\le I.
\end{equation}

Using $w=v^{-1}$ and $g^{ij}u_j=v^{-2}u_i$, the components of
$T=T^i\partial_iX$ become
\[
\begin{split}
T^i
&=v^{-1}g^{ij}H_j-Hg^{ij}(v^{-1})_j
  -\frac12H^2g^{ij}u_j\\
&=\frac1{v^2}\left(g^{ij}\partial_j(vH)-\frac12H^2u_i\right).
\end{split}
\]
On any smooth graph, $\mathcal F^i=vT^i$ satisfies
$\diver\mathcal F=v\operatorname{div}_gT=LH$
by \eqref{eq:current-residual} and $vw=1$. For a Willmore graph,
\begin{equation}\label{eq:flux}
\J=\frac1v\left[g^{-1}D(vH)-\frac12H^2Du\right],
\qquad \diver\J=0.
\end{equation}
This is the stationary form of \cite[(1.10)]{DD}, also used in
\cite{CL}. In the same coordinates, $LH=0$ reads
\begin{equation}\label{eq:H-equation}
\diver(vg^{-1}DH)+v|A^\circ|_g^2H=0.
\end{equation}

For a Willmore graph, let $\mu(E)=\mathfrak m(X(E))$ for Borel
$E\subset\Omega$. {Thus $\mu(E)$ is twice the integral of
$|\nabla_gH|_g$ along the regular nodal curves in $X(E)$, with arclength
taken on the graph.} By Lemma~\ref{lem:measure}, $\mu\ge0$ is supported
on $\{H=0\}$ and
\begin{equation}\label{eq:measure}
\mu=\diver(vg^{-1}D|H|)+v|A^\circ|_g^2|H|.
\end{equation}
Testing the intrinsic identity with $\varphi\circ X^{-1}$,
$\varphi\in C_c^\infty(\Omega)$, gives
\begin{equation}\label{eq:measure-test}
\langle\mu,\varphi\rangle
=\int_\Omega |H|\diver(vg^{-1}D\varphi)\,dx
 +\int_\Omega v|A^\circ|_g^2|H|\varphi\,dx.
\end{equation}
For $D$ as in Lemma~\ref{lem:measure}, put $\mu_D(E)=\mathfrak m_D(X(E))$.
In the base coordinates \eqref{eq:surface-signed} reads
\begin{equation}\label{eq:measure-flux}
 \diver\bigl(\sigma\mathbf1_{X^{-1}(D)}\J\bigr)=v^{-1}\mu_D,
 \qquad
 \diver\bigl(\sgn(H)\J\bigr)=v^{-1}\mu .
\end{equation}

\subsection{The sign of the mean curvature}
For later use we recall two elementary facts. If $b>0$ is smooth
and $-\Delta_g b\ge Pb$, testing with $\eta^2/b$ gives
\begin{equation}\label{eq:positive-stability-test}
 \int_\Sigma P\eta^2\,d\mu_g\le\int_\Sigma|\nabla_g\eta|_g^2\,d\mu_g
\end{equation}
for every compactly supported Lipschitz function $\eta$.
Indeed, the difference between the two sides, right minus left,
is at least $\int_\Sigma|\nabla_g\eta-\eta\nabla_g\log b|_g^2\,d\mu_g$.

If $r\ge0$ is proper and $1$-Lipschitz, write
$\eta_{1,R}=\min\{1,(\log(R/r))_+/\log R\}$ for $R>1$,
with value one at $r=0$. For $s>1$ and $F\ge0$ locally integrable,
\begin{equation}\label{eq:weighted-log-cutoff}
 \int_{\{r<t\}}F\,d\mu_g=O(t^s)
 \quad\Longrightarrow\quad
 \int_\Sigma F|\nabla_g\eta_{1,R}|_g^s\,d\mu_g
 =O((\log R)^{1-s}).
\end{equation}
Each dyadic annulus in $1<r<R$ contributes at most $C(\log R)^{-s}$.

On a complete connected noncompact surface without boundary let
$r=d_g(p_0,\cdot)$, $D_R=\{r<R\}$ and $\xi=(1-r/R)_+$.
Since $1-r/R$ is nonnegative, decreasing and convex on $[0,R]$,
B\'erard and Castillon \cite[Lemma~2.3, (2.12)]{BC} give
\begin{equation}\label{eq:intrinsic-area-bound}
 \int_{D_R}\xi^2 K\,d\mu_g\le 2\pi-\frac{2|D_R|}{R^2}.
\end{equation}
Suppose now that the surface is immersed in $\R^3$ and $Lb=0$
for some $b>0$. By \eqref{eq:positive-stability-test},
\[
 \frac{4|D_R|}{R^2}-4\pi
 \le -2\int_{D_R}\xi^2 K\,d\mu_g
 \le \int_{D_R}\xi^2|A^\circ|_g^2\,d\mu_g
 \le \frac{|D_R|}{R^2}.
\]
Thus $|D_R|=O(R^2)$. Testing again with $\eta_{1,R}$ and using
\eqref{eq:weighted-log-cutoff} with $F=1$ and $s=2$ gives $A^\circ=0$.
By Codazzi, $H$ is constant. A complete connected
noncompact totally umbilic surface is a plane, since in the spherical
case the immersion would cover a round sphere.

\begin{lemma}\label{lem:zero}
Let $u\in C^\infty(\R^2)$ have a Willmore graph. If the nodal measure $\mu$
has compact support, then $\mu=0$ and $u$ is affine.
Conversely, $\mu=0$ when $u$ is affine.
\end{lemma}
\begin{proof}
Choose $R$ with $\operatorname{supp}\mu\subset B_R$. Since
$\R^2\setminus\overline B_R$ is connected, Lemma~\ref{lem:measure}
shows that $H$ has one sign there. The vertical component of
\eqref{eq:normal-nodal} is
\[
\int_{\R^2}\frac1v\,d\mu=0.
\]
Thus $\mu=0$, since $\mu\ge0$ and $v^{-1}>0$.
Lemma~\ref{lem:measure} then shows that $H$ has one sign on the whole graph.

If $H\not\equiv0$, then $|H|$ is a positive solution of $Lb=0$
by the strong minimum principle. If $H=0$, take $b=w>0$ by
Lemma~\ref{lem:geometric-current}. The graph is complete and
noncompact, so the preceding argument gives a plane in either case.
The converse follows from $H=0$ on a plane.
\end{proof}

\section{Interior estimates for graphs}\label{sec:hessian}

For compactness we assume at first that the Hessians are locally
bounded. In Proposition~\ref{prop:local} we arrange this by rescaling
at a point where the Hessian is large.

\begin{lemma}[Compactness for Willmore graphs]\label{lem:compactness}
Let $u\in C^\infty(B_2)$ have a Willmore graph. If $|Du|\le M$ and
$|D^2u|\le M_2$ on $B_2$, then for every integer $k\ge2$,
\[
 \|u-u(0)\|_{C^k(B_1)}\le C_k(M,M_2).
\]
Let $u_j$ have smooth Willmore graphs on open sets $\Omega_j$.
Suppose each compact subset of a domain $\Omega\subset\R^2$ lies
in $\Omega_j$ for all sufficiently large $j$. If $Du_j$ and
$D^2u_j$ are locally uniformly bounded in $\Omega$ and $u_j$ is
bounded at one fixed point of $\Omega$, a subsequence converges in
$C^\infty_{\rm loc}(\Omega)$ to a Willmore graph $u$, and
$\mu_{u_j}\rightharpoonup\mu_u$ locally as measures.
\end{lemma}
\begin{proof}
Put $B^{ij}=vg^{ij}$ and $a^{ij}=v^{-1}g^{ij}$. We have
\[
 \partial_i(B^{ij}\partial_jH)=-v|A^\circ|_g^2H,
 \qquad a^{ij}u_{ij}=H .
\]
By \eqref{eq:ellipticity} the two matrices are uniformly elliptic.
Their Lipschitz norms are bounded in terms of $M,M_2$, as are the
supremum norms of $H$ and $v|A^\circ|_g^2H$ by \eqref{eq:potential}.
The interior estimates \cite[Corollary~8.36 and Theorem~6.2]{GT}
applied in turn give
\[
 \|H\|_{C^{1,1/2}(B_{7/4})}
 +\|u-u(0)\|_{C^{2,1/2}(B_{3/2})}\le C(M,M_2),
\]
where we used $|u-u(0)|\le2M$.

A $C^{r+2,1/2}$ bound for $u-u(0)$ bounds $B,a$ in $C^{r+1,1/2}$
and $v|A^\circ|_g^2H$ in $C^{r,1/2}$. Writing the first equation as
\[
 B^{ij}H_{ij}+(\partial_i B^{ij})H_j=-v|A^\circ|_g^2H ,
\]
the interior Schauder estimates give a $C^{r+2,1/2}$ bound for $H$
and then a $C^{r+3,1/2}$ bound for $u-u(0)$ on smaller disks.
Iteration between $B_{3/2}$ and $B_1$ proves the first assertion.

For the sequence, integrate the gradients along paths from the
fixed point to bound the heights locally. A diagonal subsequence
now converges smoothly on compact sets and the limit satisfies
\eqref{eq:H-equation}. For convergence of the measures, $C^2_{\rm loc}$
convergence of the graphs suffices. The integrands in
\eqref{eq:measure-test} converge uniformly on the support of each
smooth test function. Testing with a nonnegative cutoff equal to one
on a given compact set bounds the masses there. Uniform approximation
then gives convergence on continuous tests of compact support.
\end{proof}

For $\lambda>0$ and a point $x_*$, set
\begin{equation}\label{eq:scaling}
U(y)=\lambda\bigl[u(x_*+y/\lambda)-u(x_*)\bigr].
\end{equation}
At corresponding points,
\[
DU=Du,\quad D^2U=\lambda^{-1}D^2u,\quad
H_U=\lambda^{-1}H_u,\quad K_U=\lambda^{-2}K_u,\quad
\J_U=\lambda^{-2}\J_u.
\]
Thus $U$ is Willmore if $u$ is. On the regular nodal set
$|\nabla_gH|_g$ scales by $\lambda^{-2}$ and arclength by $\lambda$.
Lemma~\ref{lem:measure} therefore gives, for every Borel set $E$
in the original domain,
\begin{equation}\label{eq:measure-scaling}
 \mu_U\bigl(\lambda(E-x_*)\bigr)=\lambda^{-1}\mu_u(E).
\end{equation}

\begin{proposition}[Hessian bound by the nodal measure]\label{prop:local}
Let $u\in C^\infty(B_R(x))$ have a Willmore graph and satisfy $|Du|\le M$.
There is a constant $C_0=C_0(M)\ge1$ such that
\[
 \sup_{B_{R/2}(x)}|D^2u|
 \le C_0\bigl(R^{-1}+\mu_u(B_R(x))\bigr).
\]
\end{proposition}

\begin{proof}
It suffices to prove the estimate at $x$ and then apply it on
$B_{R/2}(y)$ for $y\in B_{R/2}(x)$. If the estimate at the center
fails, there are graphs $u_j$ with $|Du_j|\le M$ on $B_{R_j}(x_j)$
such that, writing $f_j=|D^2u_j|$,
\[
 f_j(x_j)>j\bigl(R_j^{-1}+\mu_{u_j}(B_{R_j}(x_j))\bigr).
\]
Maximize $(R_j/2-|y-x_j|)f_j(y)$ on $\overline B_{R_j/2}(x_j)$
at $x_j^*$ and put $d_j=R_j/2-|x_j^*-x_j|$, $\lambda_j=f_j(x_j^*)$.
Then $d_j\lambda_j\ge R_j f_j(x_j)/2$, so $\lambda_j\ge f_j(x_j)$.
On $B_{d_j/2}(x_j^*)$ the first factor is at least $d_j/2$,
hence $f_j\le2\lambda_j$. For the corresponding doubling lemma
in metric spaces see \cite[Lemma~5.1]{PQS}.

The rescalings \eqref{eq:scaling} at $x_j^*$ with factor $\lambda_j$
therefore satisfy, on $B_{s_j}$ with $s_j=d_j\lambda_j/2>j/4$,
\begin{equation}\label{eq:normalized-rescaling}
 U_j(0)=0,\qquad |D^2U_j(0)|=1,\qquad
 |DU_j|\le M,\qquad |D^2U_j|\le2 .
\end{equation}
By \eqref{eq:measure-scaling},
\[
 \mu_{U_j}(B_{s_j})\le
 \frac{\mu_{u_j}(B_{R_j}(x_j))}{\lambda_j}<\frac1j .
\]
Lemma~\ref{lem:compactness} gives an entire limit $U$ with
$|D^2U(0)|=1$ and $\mu_U=0$. This contradicts Lemma~\ref{lem:zero}.
\end{proof}

For a smooth Willmore graph over $\Omega$ we can remove the
derivative of $H$ from \eqref{eq:measure-flux}. Let $D$ be as in
Lemma~\ref{lem:measure} and write $\widehat D=X^{-1}(D)$. Put
\[
 P=Du/v,\qquad b=2g^{-1}D\log v+\tfrac12 HP,\qquad
 |b|\le 3\,|D^2u|/v .
\]
Here $|D\log v|=|D^2u\,Du|/v^2\le |D^2u|/v$ and
$|H|\le \sqrt2\,|D^2u|/v$. For every $\varphi\in C_c^2(\Omega)$,
\begin{equation}\label{eq:base-test}
 \int_\Omega \frac{\varphi}{v}\,d\mu_D
 =\int_{\widehat D}|H|
       \bigl(g^{ij}\varphi_{ij}-b\cdot D\varphi\bigr)\,dx .
\end{equation}
Indeed, $h_D=|H|\mathbf1_{\widehat D}$ has weak derivative
$\sigma\mathbf1_{\widehat D}DH$. By \eqref{eq:flux},
\[
 \sigma\mathbf1_{\widehat D}\J
 =g^{-1}Dh_D+h_D\bigl(g^{-1}D\log v-\tfrac12 HP\bigr).
\]
Since $g^{-1}=I-P\otimes P$, $\diver P=H$ and $DP=v^{-1}g^{-1}D^2u$,
\[
 \partial_i g^{ij}=-HP_j-(P\cdot D)P_j
                  =-HP_j-(g^{-1}D\log v)_j .
\]
Integrating by parts in the term with $Dh_D$ proves
\eqref{eq:base-test}. Adding the two signs gives the same formula
with $\mu$ and $\Omega$ in place of $\mu_D$ and $\widehat D$.

\begin{proof}[Proof of Theorem~\ref{thm:interior}]
We prove the slightly stronger estimate
\begin{equation}\label{eq:disk-bound}
 R\sup_{B_{R/2}(x)}|D^2u|+R\,\mu_u(B_{3R/4}(x))\le C(M).
\end{equation}
By \eqref{eq:scaling} and \eqref{eq:measure-scaling} we may take
$x=0$ and $R=1$. Write $f=|D^2u|$, $\mu=\mu_u$ and choose
$0\le\eta\le1$ in $C_c^\infty(B_1)$ equal to one on $B_{3/4}$.
All constants below depend only on $M$ and this fixed cutoff.
Using $\varphi=\eta^3$ in the sum of \eqref{eq:base-test} over
the two signs, we obtain
\begin{equation}\label{eq:weighted-mass}
 I:=\int\eta^3\,d\mu
 \le C\int_{B_1}(\eta f+\eta^2 f^2)\,dx
 \le C_1\left(1+\int_{B_1}\eta^2 f^2\,dx\right).
\end{equation}
Here $|D^2(\eta^3)|\le C\eta$, $|D(\eta^3)|\le C\eta^2$ and
$v\le\sqrt{1+M^2}$.

We chose the third power of $\eta$ because the same integral $I$
occurs in the estimate of $|\{\eta f>t\}|$.
For $t\ge t_0=4C_0(1+\|D\eta\|_\infty)$ and $\eta(y)f(y)>t$ put
$\rho_y=2C_0\eta(y)/t$. Extending $\eta$ by zero, we have
$\eta(z)\ge\eta(y)/2$ on $B_{\rho_y}(y)$, so this disk lies in $B_1$.
Proposition~\ref{prop:local} gives
\[
 t<\eta(y)f(y)\le t/2+C_0\eta(y)\mu(B_{\rho_y}(y)).
\]
For $z\in B_{\rho_y}(y)$ we also have $|y-z|\le 4C_0\eta(z)/t$.
Integrating in $y$ and applying Tonelli's theorem gives
\begin{align*}
 |\{\eta f>t\}|
 &\le \frac{2C_0}{t}\int_{\{\eta f>t\}}\eta(y)\mu(B_{\rho_y}(y))\,dy\\
 &\le \frac{4C_0}{t}\int_{B_1}\eta(z)\,|B_{4C_0\eta(z)/t}|\,d\mu(z)
 \le \frac{C}{t^3}\,I .
\end{align*}

For any $s\ge t_0$ the layer cake formula gives
\[
 \int_{B_1}\eta^2 f^2\,dx
 =2\int_0^\infty t\,|\{\eta f>t\}|\,dt
 \le \pi s^2+\frac{C_2 I}{s}.
\]
Fix $s=\max\{t_0,2C_1C_2\}$. Inserting this estimate in
\eqref{eq:weighted-mass} gives $I\le C_1(1+\pi s^2)+I/2$.
Thus $\mu(B_{3/4})\le I\le 2C_1(1+\pi s^2)\le C(M)$.
Proposition~\ref{prop:local} on $B_{1/4}(y)$ for $y\in B_{1/2}$
now proves \eqref{eq:disk-bound}. On an entire graph with bounded
slope we let $R\to\infty$ at each $x$ and obtain $D^2u=0$.
\end{proof}

In Lemma~\ref{lem:compactness} the sequence therefore has a smoothly
convergent subsequence as soon as $Du_j$ is locally uniformly bounded
and $u_j$ is bounded at one fixed point. Apply \eqref{eq:disk-bound}
on a finite covering of each compact set.

\begin{lemma}[Global graph criterion]\label{lem:global-graph}
Let \(X:\Sigma^2\to\R^3\) be a connected, oriented, smooth immersion
without boundary, complete in its induced metric. Suppose that there
are a unit vector \(e\) and a number \(\delta>0\) such that its chosen
unit normal satisfies
\[
\langle\boldsymbol{\nu},e\rangle\ge\delta\quad\hbox{everywhere on }\Sigma.
\]
Then the orthogonal projection \(P=\pi_{e^\perp}\circ X\) is a
diffeomorphism from \(\Sigma\) onto \(e^\perp\). In these coordinates
\(X\) is an entire graph with slope at most
\(\sqrt{\delta^{-2}-1}\).
\end{lemma}

\begin{proof}
Since $|\nabla_g z|_g^2=1-w^2$,
\[
 |dP(\xi)|^2=|\xi|_g^2-|dz(\xi)|^2
       \ge w^2|\xi|_g^2\ge\delta^2|\xi|_g^2 .
\]
Thus $P$ is a local isometry for the complete metric
$P^*g_{\rm eucl}$, which lies between $\delta^2g$ and $g$.
By \cite[Theorem~6.23]{Lee} it covers the simply connected plane
$e^\perp$ and hence is a diffeomorphism. The slope bound follows
from $w=(1+|Du|^2)^{-1/2}$.
\end{proof}

\subsection{Higher derivatives and comparison}

\begin{theorem}[Interior curvature estimates]\label{thm:higher}\leavevmode
\begin{enumerate}
\item[(i)]
Let $u$ be smooth on a disk $B_R(x_0)\subset\R^2$. If its graph is
Willmore and $|Du|\le M$, then for each integer $m\ge0$ and
$0<\alpha\le1$,
\[
 R^{m+1}\|D^{m+2}u\|_{L^\infty(B_{R/2}(x_0))}
 +R^{m+1+\alpha}[D^{m+2}u]_{C^{0,\alpha}(B_{R/2}(x_0))}
 \le C_m(M).
\]
If $\tilde u$ satisfies the same hypotheses, or is affine with
arbitrary slope, then $f=u-\tilde u$ satisfies
\begin{equation}\label{eq:graph-comparison}
 \sum_{j=0}^k R^j\|D^jf\|_{L^\infty(B_{R/2}(x_0))}
 \le C_{k,p}(M)
 \left(\frac1{|B_R|}\int_{B_R(x_0)}|f|^p\,dx\right)^{1/p}
\end{equation}
for every integer $k\ge0$ and $0<p<\infty$.
\item[(ii)]
Let $X:\Sigma^2\to\R^3$ be a smooth oriented Willmore immersion, and
suppose $D_R=B_R^g(p)$ has compact closure in the interior of $\Sigma$.
If $\langle\boldsymbol{\nu},e\rangle\ge\delta>0$ on $D_R$ for a fixed unit vector $e$, then
\begin{equation}\label{eq:plane-excess}
 R^{m+1}\sup_{D_{R/2}}|\nabla_g^m A|_g
 \le C_m(\delta)\min\left\{1,\,
 \inf_{\Pi}\frac1{R^3}\int_{D_R}\operatorname{dist}(X,\Pi)\,d\mu_g\right\}
\end{equation}
for every integer $m\ge0$. The infimum is over all affine planes
in $\R^3$.
\end{enumerate}
\end{theorem}

\begin{proof}[Proof of Theorem~\ref{thm:higher}]
\emph{(i).} Replacing $u$ by $u(x_0+R\,\cdot\,)/R$ we may take
$x_0=0$ and $R=1$. By \eqref{eq:disk-bound} on disks of radius
$1/8$ we have $|D^2u|\le C(M)$ on $B_{7/8}$.
Lemma~\ref{lem:compactness} on smaller disks gives
\[
 \|Du\|_{C^j(B_{3/4})}\le C_j(M),\qquad j\ge0.
\]
Integration along segments in $B_{1/2}$ gives the first assertion,
since its diameter is one.

To compare two graphs we use the operator
$L_u h=a^{ij}\partial_{ij}h$, where $a=v^{-1}g^{-1}$.
Since $B=vg^{-1}=v^2a$ and $H=L_u u$, \eqref{eq:H-equation} reads
\[
 L_u^2u=-v^{-2}(\partial_i B^{ij})\partial_jH
             -v^{-1}|A^\circ|_g^2H=:G[u].
\]
The right hand side depends smoothly on $Du,D^2u,D^3u$. Subtraction gives
\begin{equation}\label{eq:factored-difference}
 L_u^2 f=G[u]-G[\tilde u]+(L_{\tilde u}^2-L_u^2)\tilde u
        =\sum_{1\le|\gamma|\le3}c_\gamma D^\gamma f .
\end{equation}
The coefficients of $L_u^2$ involve derivatives of $u$ only
up to order three. Taking differences of these coefficients leaves
at most four derivatives on $\tilde u$. The mean value formula and
the bounds just proved give $\|c_\gamma\|_{C^j(B_{3/4})}\le C_j(M)$.
If $\tilde u$ is affine, $L_u^2 f=G[u]$. In this case expand $G$
in its last two arguments about $(0,0)$, keeping $Du$ fixed.

It suffices to treat $k\ge4$. For $p>0$ put
\[
 d(x)=3/4-|x|,\qquad
 S=\max_{B_{3/4}} d(x)^{2/p}\sum_{j=0}^k d(x)^j |D^j f(x)|.
\]
Choose a maximum point $x$ and put $\rho=d(x)$. If $S>0$, set
$F(z)=\rho^{2/p}f(x+\rho z/2)/S$ on $B_1$.
As $d(x+\rho z/2)\ge \rho/2$, we have
\[
 \|F\|_{C^k(B_1)}\le C_{k,p},\qquad
 \sum_{j=0}^k 2^j|D^jF(0)|=1,\qquad
 \int_{B_1}|F|^p\,dz\le 4S^{-p}\int_{B_1}|f|^p\,dx .
\]
In \eqref{eq:factored-difference} the rescaled coefficients on the
right acquire factors $(\rho/2)^{4-|\gamma|}$. Hence the right hand
side for $F$ is bounded in $C^{k-4,1/2}(B_1)$. Applying the interior
Schauder estimate \cite[Theorem~6.2]{GT} first to $L F$ and then
to $F$, where $L$ has coefficients $a^{ij}(x+\rho z/2)$, gives
$\|F\|_{C^{k,1/2}(B_{1/2})}\le C_{k,p}(M)$. Here we use
\eqref{eq:ellipticity} and differentiate the equations on smaller
disks. If $\int_{B_1}|F|^p$ could tend to zero, a subsequence would
converge to zero in $C^k(\overline B_{1/4})$, contrary to the
normalization at zero. Thus $S\le C_{k,p}(M)\|f\|_{L^p(B_1)}$, which gives
\eqref{eq:graph-comparison}, since $d\ge1/4$ on $B_{1/2}$.

\smallskip
\noindent\emph{(ii).} Again let $R=1$. Rotate so that $e=e_3$ and
put $P=\pi_{e^\perp}\circ X$. As in Lemma~\ref{lem:global-graph},
$|(dP)^{-1}|\le\delta^{-1}$. Fix $y\in D_{1/2}$. For $|\xi|<\delta/2$
lift the segment $P(y)+t\xi$ by solving
\[
 \dot\gamma(t)=(dP_{\gamma(t)})^{-1}\xi,\qquad \gamma(0)=y.
\]
Up to time one the lift stays in the compact ball about $p$ of
radius $d_g(p,y)+|\xi|/\delta<1$. Thus $\Phi(\xi)=\gamma(1)$ exists,
depends smoothly on $\xi$ and satisfies $P\circ\Phi(\xi)=P(y)+\xi$.
This gives a single graph through $y$ with $|Du|\le\sqrt{\delta^{-2}-1}$
on $B_{\delta/2}(P(y))$. We use only this branch of the immersion.

Translate $P(y)$ to zero. Since $A_{ij}=u_{ij}/v$ and
$g_{ij}=\delta_{ij}+u_i u_j$, part~(i) gives
\[
 |\nabla_g^m A|_g(y)
 \le C_m(\delta)\sum_{j=2}^{m+2}|D^j u(0)|\le C_m(\delta).
\]
Indeed each term contains at least one derivative of order two or
higher. For a plane $\Pi$ with unit normal $(\zeta,\beta)$ write
$h(x)=\zeta\cdot x+\beta u(x)-c$ for the signed distance on this
graph. By \eqref{eq:graph-comparison} with $p=1$,
\[
 \sum_{j=1}^{m+2}|D^jh(0)|
 \le C_m(\delta)\int_{B_{\delta/2}}|h|\,dx
 \le C_m(\delta)\int_{D_1}\operatorname{dist}(X,\Pi)\,d\mu_g .
\]
For $\beta\ne0$ apply the estimate to $h/\beta$, and for $\beta=0$
the inequality follows by integration of an affine function.
If $|\beta|\ge\delta/2$, the terms with $j\ge2$ give the claim.
Otherwise $|Dh(0)|\ge|\zeta|-|\beta||Du(0)|\ge(\sqrt3-1)/2$,
so the uniform estimate suffices. Scaling back proves
\eqref{eq:plane-excess}.
\end{proof}

\begin{corollary}[Bounded slope on annuli]\label{cor:thin-annuli}
Let $u\in C^\infty(\R^2)$ have a Willmore graph with $|Du|\le M$ on
$A_j=\{R_j<|x|<R_j+d_j\}$, where $R_j\to\infty$ and $0<d_j\le R_j$.
Then $u$ is affine if $R_j/d_j^2\to0$, or if
$R_j\operatorname{osc}_{A_j}u/d_j^3\to0$.
\end{corollary}
\begin{proof}
Write $R=R_j$ and $d=d_j$. At each point of
$V=\{R+d/3<|x|<R+2d/3\}$ we can apply \eqref{eq:disk-bound}
on a disk of radius $d/3$. Thus $|H|+|b|\le C(M)/d$ on $V$.
Comparing with a constant in \eqref{eq:graph-comparison} gives also
$|H|\le C(M)d^{-2}\operatorname{osc}_{A_j}u$ there.
Choose a nonnegative radial cutoff equal to one on $B_{R+d/3}$
and zero outside $B_{R+2d/3}$, with first and second derivatives
bounded by $C/d$ and $C/d^2$, respectively. Summing
\eqref{eq:base-test} over both signs gives
\[
 \int_{B_R}\frac1v\,d\mu
 \le \frac{C(M)}{d^2}\int_V|H|\,dx
 \le C(M)\min\left\{\frac R{d^2},\frac R{d^3}\operatorname{osc}_{A_j}u\right\}.
\]
Letting $j\to\infty$ gives $\mu=0$ since $v^{-1}>0$ everywhere.
Lemma~\ref{lem:zero} finishes the proof.
\end{proof}

\subsection{Weak solutions of the graph equation}
For $u\in W^{1,\infty}_{\rm loc}(\Omega)$, $\Omega\subset\R^2$ open,
write $P=Du/v$, $a=v^{-1}g^{-1}$ and suppose
$H=\diver P\in L^2_{\rm loc}(\Omega)$. Then $u\in W^{2,2}_{\rm loc}$.
Indeed, for difference quotients in a coordinate direction,
\[
 \diver(a_tD\delta_tu)=\delta_tH ,
\]
where $a_t$ is the average of the derivative of
$p\mapsto p/\sqrt{1+|p|^2}$ between the two gradients.
Fix a disk $\Omega'\Subset\Omega$ and $\eta\in C_c^\infty(\Omega')$.
For $|t|$ small, \eqref{eq:ellipticity} holds uniformly on $\Omega'$
and $\supp\eta+B_{|t|}\subset\Omega'$. Test with $\psi=\eta^2\delta_tu$
and use discrete integration by parts to get
\[
 \left|\int\delta_t H\,\psi\,dx\right|
 \le\|H\|_{L^2(\Omega')}\|\delta_{-t}\psi\|_2
 \le\|H\|_{L^2(\Omega')}\|D\psi\|_2 .
\]
Since $\delta_tu$ is locally bounded,
Young's inequality gives a uniform bound for $\|\eta D\delta_tu\|_2$.
Consequently
\begin{equation}\label{eq:weak-mean}
 \diver(aDu_k)=\diver(He_k),\qquad a^{ij}u_{ij}=H\quad\text{a.e.},
\end{equation}
where the first equality holds in distributions.

Differentiating $2\mathcal W$ in the direction $\varphi e_3$ gives
the scalar equation
\begin{equation}\label{eq:weak-vertical}
 \int_\Omega\left(vH\diver(aD\varphi)
       +\tfrac12H^2 P\cdot D\varphi\right)\,dx=0
 \qquad(\varphi\in C_c^\infty(\Omega)).
\end{equation}
Indeed, the variations of $H$ and $v$ are $\diver(aD\varphi)$ and
$P\cdot D\varphi$. For smooth graphs this is \eqref{eq:flux}.
For a weak Willmore immersion in the sense of Rivi\`ere
\cite[Definition~I.2 and Theorem~I.3]{Riv}, the image is already
locally real analytic. On a Lipschitz graph the slope bound on
secants excludes vertical tangent vectors, so projection gives
analytic graph coordinates. Here we assume only the scalar equation
\eqref{eq:weak-vertical}. For the clamped boundary value problem
with small data see Gulyak~\cite{Gul26}.

\begin{proposition}[Regularity for vertical variations]\label{prop:weak-graph}
Let $u\in W^{1,\infty}_{\rm loc}(\Omega)$ with
$H=\diver(Du/v)\in L^2_{\rm loc}(\Omega)$ satisfy \eqref{eq:weak-vertical}.
Then $u$ is smooth if $H\in L^p_{\rm loc}$ for some $p>2$.
For $H\in L^2_{\rm loc}$ the same conclusion holds if every point
has a disk neighborhood on which
\[
 |Du|\le M,\qquad
 \operatorname*{ess\,sup}_{x,y}|Du(x)-Du(y)|\le\varepsilon(M)
\]
for a sufficiently small $\varepsilon(M)>0$. In particular this
includes $u\in C^1$. In both cases Theorem~\ref{thm:higher}(i) applies.
\end{proposition}

\begin{proof}
We first show that $D^2u$ belongs locally to $L^s$ for some $s>2$.
Work in a disk with the stated slope bound and, in the second case,
also the oscillation bound. In any square $Q$ of side $r$ compactly
contained in the disk choose $\ell$ affine with $D\ell=(Du)_Q$ and
$(u-\ell)_Q=0$, where parentheses denote averages. Put $f=u-\ell$
and take $0\le\eta\le1$ supported in $Q$, equal to one on the
concentric half square, with $r|D\eta|+r^2|D^2\eta|\le C$.
Testing the first equation in \eqref{eq:weak-mean} with $\eta^4 f_k$
and summing in $k$ gives
\begin{equation}\label{eq:weak-hess}
 \int_Q\eta^4|D^2u|^2\,dx
 \le C(M)\int_Q\left(\eta^4H^2+r^{-2}|Df|^2\right)\,dx .
\end{equation}

In the second case $|Df|+r^{-1}|f|\le3\varepsilon(M)$ a.e.
Test \eqref{eq:weak-vertical} with $\eta^4 f$. Mollification is
permissible since the second derivatives converge in $L^2$ and
the gradients converge a.e. with a uniform bound. We have
\[
 \diver(aD(\eta^4 f))=\eta^4 H+\eta^4(\diver a)\cdot Df
    +2aD(\eta^4)\cdot Df+f\diver(aD(\eta^4)).
\]
Since $|Da|+|H|\le C(M)|D^2u|$, all terms in the first variation
containing $Da$ or $H^2P$ are bounded by
$C(M)\varepsilon(M)|D^2u|^2$. The remaining cutoff terms are
bounded by $C(M)\eta^2|H|(r^{-1}|Df|+r^{-2}|f|)$. Thus by Young's
and Poincar\'e's inequalities,
\[
 \int_Q\eta^4 H^2\,dx
 \le C(M)\varepsilon(M)\int_Q|D^2u|^2\,dx
   +C(M)r^{-2}\int_Q|Df|^2\,dx .
\]
Here the first integral on the right extends over the whole square.
Combining with \eqref{eq:weak-hess} and using Sobolev--Poincar\'e
we get in both cases
\[
 (|D^2u|^2)_{\frac12 Q}
 \le C(M)\left[\bigl((|D^2u|^{4/3})_Q\bigr)^{3/2}
                      +(h^2)_Q\right]+\theta (|D^2u|^2)_Q ,
\]
where $(h,\theta)=(H,0)$ in the first case and
$(h,\theta)=(0,C(M)\varepsilon(M))$ in the second.
Apply the reverse H\"older lemma of Giaquinta and Modica \cite{GM}
to $|D^2u|^{4/3}$ with exponent $3/2$ and datum $|h|^{4/3}$.
The datum has integrability exponent strictly above $3/2$.
Choosing $\varepsilon(M)$ so that $\theta$ is sufficiently small
gives the claimed higher integrability.

Now $u\in W^{2,s}_{\rm loc}\cap C^1$ with $s>2$. We can apply the
interior regularity theorem of Gulyak \cite[Theorem~36]{Gul} on
each compactly contained disk, with weight exponent zero and the
Dirichlet traces of $u$. Indeed, putting $F=vH$, our equation is
\[
 \partial_{ij}(a^{ij}F)
   =\diver\bigl(F\diver a+\tfrac12 H^2P\bigr).
\]
This is the graph equation in \cite[Lemma~18]{Gul}, with
$Q$ there equal to $v$ here. The identity passes to the limit
under smooth approximation in $W^{2,s}$, since the terms under
two derivatives converge in $L^s$ and those under one derivative
in $L^{s/2}$. Thus $u$ is smooth.
\end{proof}

\section{Curvature growth on nodal domains}\label{sec:rigidity}

\subsection{The quotient on a nodal domain}\label{subsec:quotient}
On a component of $\{H\ne0\}$ the two solutions $q_c$ and $|H|$
of $Lf=0$ give a divergence equation for $q_c/|H|$. At a regular
boundary point where $w>0$ this quotient tends to $+\infty$.

\begin{lemma}[A quotient estimate]\label{lem:nodal-domain}
Let $D$ be as in Lemma~\ref{lem:measure} and suppose $w\ge0$ on $\partial D$.
Put $h=|H|$ and fix $c\in\R$.
For every compactly supported Lipschitz function $\eta$ on $\Sigma$
and every $\lambda>0$ we have
\begin{equation}\label{eq:one-sided-square}
 \int_{D\cap\{\eta=1\}}
 \frac{|T|_g^2}{(\lambda h+(q_c)_+)^2}\,d\mu_g
 \le\int_D\left(h+\frac{(q_c)_-}{\lambda}\right)^2
            |\nabla_g\eta|_g^2\,d\mu_g .
\end{equation}
If $D$ is connected and relatively compact with nonempty boundary,
then $q_0$ is a constant multiple of $H$ in $D$ and $w=0$ on $\partial D$.
No such $D$ exists if $w\ge0$ in a neighborhood of $\partial D$.
\end{lemma}
\begin{proof}
Put $t=q_c/h$ in $D$. Then
\[
 h^2\nabla_gt=-\sigma T,\qquad \operatorname{div}_g(h^2\nabla_gt)=0 .
\]
A related quotient argument for positive solutions on $\R^n$
appears in Ambrosio and Cabr\'e \cite[Proposition~2.1]{AC}.
Here $h$ vanishes on the nodal boundary.

We use tests of the form $\eta^2 F(t)$.
Let $F>0$ be $C^1$ on $\R$ with $F'<0$, $F'(t)=O(t^{-2})$ as
$t\to+\infty$ and $F/\sqrt{-F'}\le C_F(1+|t|)$. Put
$F_\infty=F(+\infty)$ and $G=hF(t)/\sqrt{-F'(t)}$. Then
\begin{equation}\label{eq:quotient-square}
 F_\infty\int_\Sigma\eta^2w\,d\mathfrak m_D+
 \int_D\left|G\nabla_g\eta+
     \sigma\eta\frac{\sqrt{-F'(t)}}h T\right|_g^2\,d\mu_g
 =\int_D G^2|\nabla_g\eta|_g^2\,d\mu_g .
\end{equation}
First suppose $\supp\eta$ misses the common zeros of $H$ and $q_c$.
On $\partial D\cap\supp\eta$ we have $q_c=w>0$. Since
$s\mapsto F(1/s)$ is Lipschitz near $0$ from the right, setting
$F(t)=F_\infty$ off $D$ gives a locally Lipschitz extension there.
Testing \eqref{eq:surface-signed} with $\eta^2 F(t)$ gives
\[
 F_\infty\int_\Sigma\eta^2w\,d\mathfrak m_D
 =\int_D\left(\eta^2 F'(t)\frac{|T|_g^2}{h^2}
       -2\sigma\eta F(t)\langle T,\nabla_g\eta\rangle_g\right)d\mu_g .
\]
This test follows by uniform and $W^{1,2}$ approximation on a common
compact set. Completing the square gives \eqref{eq:quotient-square}.

In general set $d=h+|q_c|$ and replace $\eta$ by $\eta\chi(d/\delta)$,
where $\chi$ is zero on $[0,1]$, one on $[2,\infty)$ and linear in
between. Since $G\le C_F d$ and
\[
 d|\nabla_g\chi(d/\delta)|_g
 \le2\mathbf1_{\{\delta<d<2\delta\}}|\nabla_g d|_g ,
\]
$G\nabla_g(\eta\chi(d/\delta))\to G\nabla_g\eta$ in $L^2(D)$.
The boundary term converges since $w=0$ on $\{d=0\}$.
Fatou's lemma first gives finiteness of the integral of the square.
Thus $\eta\sqrt{-F'(t)}\,T/h\in L^2(D)$ as well, and we may pass
to the limit in the identity.

To obtain \eqref{eq:one-sided-square}, take
\[
 F(t)=\frac{1}{\lambda+t_+}+\frac{t_-}{\lambda^2},\qquad \lambda>0.
\]
Then $-F'=(\lambda+t_+)^{-2}$ and $G=h+(q_c)_-/\lambda$.
Keeping the square only on $\{\eta=1\}$, where $\nabla_g\eta=0$
almost everywhere, gives \eqref{eq:one-sided-square}.
For $q_c>0$ the square in \eqref{eq:quotient-square} is
$(q_c+\lambda h)^2|\nabla_g(\eta h/(q_c+\lambda h))|_g^2$.
This is the ground state transformation applied to $h$ and
$q_c+\lambda h$. For the classical identity on a bounded $C^1$ domain
see Pinchover and Tintarev \cite[Lemma~2.4]{PT}.

Suppose $D$ is connected and relatively compact with nonempty
boundary. Taking $\eta=1$ near $\overline D$ gives $T=0$ in $D$.
Thus $q_0/h$ is constant, so $w=(c-z)H/2$ in $D$ for some $c\in\R$.
By continuity $w=0$ on $\partial D$.

If $w\ge0$ near $\partial D$, then $\nabla_gw=0$ on $\partial D$.
Differentiating the last identity from inside $D$ gives $z=c$
at every regular boundary point, hence on $\partial D$.
Since $|\nabla_gz|_g^2=1-w^2=1$ there, the level $z=c$ is smooth
near the boundary. By Cheng's theorem a critical zero on $\partial D$ would give two
boundary arcs with distinct tangent lines, namely the sides of a
sector of $D$. Thus $\partial D$ is a compact regular curve, possibly
with several components. On it $S\nabla_gz=-\nabla_gw=0$ and
$\tr S=H=0$, so $S=0$. Along any component $\Gamma$ the normal is therefore constant,
say $\nu_0$. Thus $X(\Gamma)$ lies in a plane with normal $\nu_0$
and in the plane of height $c$. The two planes are perpendicular. A closed regular
curve cannot be immersed in their line of intersection.
\end{proof}

\begin{remark}
On bounded $C^4$ domains Bergner and Jakob \cite{BJ,BJe} proved
minimality for Willmore graphs with $H=0$ on the boundary.
They also proved the inradius bound $2/h$ below, with $H/2$ as
their mean curvature. For this bound we need no regularity of the
boundary.
Let $\Omega\subset\R^2$ be a bounded domain and let $u\in C^\infty(\Omega)$
have a Willmore graph with $H\in C^0(\overline\Omega)$. If $\sigma H\ge h>0$
on $\partial\Omega$ for some $\sigma=\pm1$, then $\sigma H\ge h$ in
$\Omega$ and $\operatorname{inrad}(\Omega)\le2/h$. If $|Du|\le M$ as well, then
\[
 \operatorname{inrad}(\Omega)\le\frac{2M}{h\sqrt{1+M^2}} .
\]
Indeed, after reflection we can take $\sigma=1$. A negative nodal
domain would be relatively compact, contrary to Lemma~\ref{lem:nodal-domain}.
Thus $H$ is superharmonic and $H\ge h$ by the minimum principle.
For $B_r\Subset\Omega$ with outward unit normal $n$, the argument of Heinz \cite{Heinz} gives
\[
 h\pi r^2\le\int_{B_r} H\,dx
   =\int_{\partial B_r}\frac{Du\cdot n}{\sqrt{1+|Du|^2}}\,ds
   \le 2\pi r\sup_{\partial B_r}\frac{|Du|}{\sqrt{1+|Du|^2}} .
\]
Divide by $\pi r$ and take the supremum over all such disks.
Spherical caps give equality.
\end{remark}

\subsection{Flux across the nodal set}
We recover the flux at the nodal boundary by the following limit
of measures. It holds for $h=|H|$ without a sign condition on $w$.
\begin{equation}\label{eq:recover-flux}
 \mathbf1_D\,\frac{\tau|T|_g^2}{(\tau h+|q_c|)^2}\,d\mu_g
 \ \rightharpoonup\ |w|\,d\mathfrak m_D \qquad(\tau\to\infty).
\end{equation}
To see this, put $b=q_c/(\tau h+|q_c|)$, with value zero at common
zeros. In $D$ we have
$\nabla_g b=-\sigma\tau T/(\tau h+|q_c|)^2$.
For $\varphi\in C_c^\infty(\Sigma)$ test \eqref{eq:surface-signed}
with $\varphi b$ to get
\[
 \int_D\varphi\,\frac{\tau |T|_g^2}{(\tau h+|q_c|)^2}\,d\mu_g
 =\int_\Sigma\varphi|w|\,d\mathfrak m_D
  +\sigma\int_D b\langle T,\nabla_g\varphi\rangle_g\,d\mu_g .
\]
For the test with $b$, first insert the cutoff $\chi(d/\delta)$ used above.
On $\supp\varphi$ we have $|T|_g\le C d$ by \eqref{eq:intrinsic-current}.
Thus the term with $\nabla_g\chi$ tends to zero and the density
on the left is bounded for fixed $\tau>0$. Since $|b|\le1$ and
$b\to0$ in $D$, dominated convergence proves \eqref{eq:recover-flux} on smooth test
functions and hence on continuous ones of compact support by positivity.

Let $r\colon\Sigma\to[0,\infty)$ be proper and $1$-Lipschitz with
$|z-c|\le r$ for some $c\in\R$. On a complete connected surface we
may take $r=d_g(p_0,\cdot)$ and $c=z(p_0)$, and for a proper immersion
we may take $r=|X|$ and $c=0$. If $w\ge0$ on $\Sigma$, then for each
$D$ as in Lemma~\ref{lem:measure} we have
\begin{equation}\label{eq:radial-flux}
 \liminf_{R\to\infty}\frac1R\int_{D\cap\{R<r<2R\}}H^2\,d\mu_g
 \ge \int_\Sigma w\,d\mathfrak m_D .
\end{equation}
In fact it suffices that $w\ge0$ on $\partial D$ and
$\int_{D\cap\{R<r<2R\}} w_-^2\,d\mu_g=o(R^3)$.

To see this, take $\eta$ equal to one for $r\le R$, zero for $r\ge2R$
and linear in $r$ in between. On $D\cap\{r\le2R\}$ we have
\[
 q_{c-2\sigma R}=q_c+Rh\ge w .
\]
Use this center in \eqref{eq:one-sided-square} with
$\lambda=\varepsilon R$, $\varepsilon>0$, and put $\tau=(1+\varepsilon)R$
and $U_R=D\cap\{R<r<2R\}$.
Since $\lambda h+(q_c+Rh)_+\le\tau h+|q_c|$, we obtain
\[
 \left(\int_{D\cap\{r<R\}}\frac{\tau |T|_g^2}{(\tau h+|q_c|)^2}\,d\mu_g\right)^{1/2}
 \le\frac{\sqrt\tau}{R}
 \left(\|H\|_{L^2(U_R)}+\frac{\|w_-\|_{L^2(U_R)}}{\varepsilon R}\right).
\]
Test \eqref{eq:recover-flux} with $0\le\varphi\le1$ of compact support
and then exhaust $\Sigma$. The lower limit of
the left hand side is at least $(\int_\Sigma w\,d\mathfrak m_D)^{1/2}$.
For fixed $\varepsilon$ the term with $w_-$ tends to zero.
Letting $\varepsilon\downarrow0$ proves \eqref{eq:radial-flux}.

\subsection{The height on a nodal domain}
On a nodal domain $D\subset\Omega_\sigma$ put
\[
 \tau=\frac{2q_0}{|H|}=\sigma z+\frac{2w}{|H|}.
\]
The sphere tangent at $X(p)$ with the same oriented mean curvature has
center $C(p)=X(p)+2\boldsymbol{\nu}(p)/H(p)$, since both principal
curvatures with the chosen normal are $H(p)/2$. Thus
$\tau=\sigma\langle C,e\rangle$. For $w>0$ the inequality $\tau<b$ implies
$\sigma z<b$, and $\tau$ tends to $+\infty$ at every point of $\partial D$.

\begin{lemma}[Restriction to a sublevel set]\label{lem:sublevel}
Let $X$ be a smooth oriented Willmore immersion with $w>0$.
Let $D$ be a connected component of $\Omega_\sigma$ with nonempty
boundary. For each $b>\inf_D \tau$ there are a compact
set $K_b\subset D$ and a constant $c_b>0$ such that
\begin{equation}\label{eq:sublevel-test}
 c_b\le \int_{D\cap\{\tau<b\}}
 \left(\lambda+\frac{(b-\sigma z)^2}{\lambda}\right)
 H^2|\nabla_g\eta|_g^2\,d\mu_g
\end{equation}
for every $\lambda\ge1$ and every compactly supported Lipschitz
function $\eta$ equal to one on $K_b$.
\end{lemma}

\begin{proof}
Put $p=(b-\tau)_+$ and $F(s)=s+\lambda s/(1+s)$ for $s\ge0$.
The support of $\eta^2 F(p)$ is compact in $D$, since $p$ vanishes
near each boundary point. By \eqref{eq:intrinsic-current},
$H^2\nabla_g \tau=-2\sigma T$. Test $\operatorname{div}_g(H^2\nabla_g \tau)=0$
with $\eta^2 F(p)$. Since $\nabla_gp=-\nabla_g \tau$ on $\{p>0\}$,
Cauchy--Schwarz gives
\[
 \int_D\eta^2 H^2 F'(p)|\nabla_gp|_g^2\,d\mu_g
 \le4\int_D H^2\frac{F(p)^2}{F'(p)}|\nabla_g\eta|_g^2\,d\mu_g .
\]
Here $F'(p)=1+\lambda/(1+p)^2$ and $F(p)^2/F'(p)\le
2(p^2+\lambda^2)\mathbf1_{\{p>0\}}$. The function $p$ is positive
somewhere and zero near $\partial D$. Hence on some compact
$K_b\subset D$ the integral of $H^2|\nabla_gp|_g^2/(1+p)^2$ is
strictly positive. Divide by $\lambda$ and use $p\le b-\sigma z$
on $\{p>0\}$.
\end{proof}

For an entire Willmore graph take $z=u$, $w=v^{-1}$ and $\rho=|X|$.
If the graph is nonplanar, $H$ changes sign by Lemma~\ref{lem:zero},
so Lemma~\ref{lem:sublevel} applies to every nodal domain. Write
\[
 h_{\sigma,R}=\sup_{\Sigma_{2R}}(\sigma u)_-,\qquad
 E_{\sigma,b}(R)=\int_{\mathcal A_R\cap\{\sigma u<b\}}H_\sigma^2\,d\mu_g .
\]
Take $\eta_R$ equal to one for $\rho\le R$, zero for $\rho\ge2R$
and linear in between. Since $|\nabla_g\rho|_g\le1$ away from the origin,
\eqref{eq:sublevel-test} with $\lambda=1+|b|+h_{\sigma,R}$ gives
\begin{equation}\label{eq:restricted-growth}
 E_{\sigma,b}(R)\ge\int_{D\cap\mathcal A_R\cap\{\tau<b\}}H^2\,d\mu_g
 \ge c_{D,b}\,\frac{R^2}{1+h_{\sigma,R}}
 \qquad(R\ \text{sufficiently large}).
\end{equation}
Here $b$ can be any fixed number greater than $\inf_D \tau$.

\begin{proof}[Proof of Theorem~\ref{thm:annular-mean}]
The last assertion follows from \eqref{eq:restricted-growth}
since $\sigma u<\tau$ on $D$. The boundary of $D$ contains a
regular nodal arc by Lemmas~\ref{lem:measure} and~\ref{lem:zero}.
Thus \eqref{eq:radial-flux} with $r=\rho$ and $c=0$ gives
\[
 \liminf_{R\to\infty}\frac1R\int_{\mathcal A_R\cap D}H^2\,d\mu_g
 \ge \int_\Sigma w\,d\mathfrak m_D>0 .
\]

It remains to estimate the integral in terms of the oscillation.
For large $R$ take $c$ to be the midpoint of the range of $u$ on
$\mathcal A_R\cap D$ and let $\ell$ be the oscillation there.
In \eqref{eq:quotient-square} take $\eta=\eta_R$ and
$F(t)=2-\arctan(t/\lambda)$, $\lambda>0$. Then
$F_\infty=2-\pi/2>0$ and $G^2\le C(\lambda H^2+q_c^2/\lambda)$.
Since $|q_c|\le w+\ell|H|/4$ on the annulus in $D$ we obtain
\[
 0<b_D\le\int_\Sigma\eta_R^2 w\,d\mathfrak m_D
 \le \frac{C}{R^2}\left[
 \left(\lambda+\frac{\ell^2}{\lambda}\right)
 \int_{\mathcal A_R\cap D}H^2\,d\mu_g
 +\frac1\lambda\int_{\Sigma_{2R}}w^2\,d\mu_g\right].
\]
The last integral is at most $4\pi R^2$ since $w\,d\mu_g=dx$.
Take $\lambda=\lambda_D+\ell$ with $\lambda_D\ge1$ so large that
$4\pi C/\lambda_D\le b_D/2$.
\end{proof}

\begin{corollary}\label{cor:height}
On every nonplanar entire Willmore graph there are $a<b$ and
$R_0>0$ such that every bounded domain $U\subset\R^2$ containing
$\overline B_{R_0}$ satisfies
\[
 \inf_{\partial U\cap\{H>0\}}u<a<b<\sup_{\partial U\cap\{H<0\}}u .
\]
\end{corollary}
\begin{proof}
Put $s=u+2w/H$ on $\{H\ne0\}$, so $\tau=\sigma s$ on $\Omega_\sigma$.
Both signs occur by Lemma~\ref{lem:zero}. We claim that
\[
 \inf_{\{H>0\}}s<\sup_{\{H<0\}}s .
\]
Otherwise take $\sup_{\{H<0\}}s\le c\le\inf_{\{H>0\}}s$.
Then $q_c=H(s-c)/2\ge0$ off the nodal set, and $q_c=w>0$ on it.
Since $Lq_c=0$, the strong minimum principle gives $q_c>0$.
The argument following \eqref{eq:intrinsic-area-bound} gives a plane.

Choose $a<b$ strictly between the two bounds and a disk $B_{R_0}$
meeting both $\{H>0,\,s<a\}$ and $\{H<0,\,s>b\}$.
Every component of either set is unbounded. Indeed, its closure
avoids the nodal set since $\tau$ tends to $+\infty$ there.
On a bounded component $s$ would attain an interior extremum with
constant boundary values, contrary to $\operatorname{div}_g(H^2\nabla_gs)=0$.
Thus both sets meet $\partial U$. On the first $u<s$, and on
the second $u>s$.
\end{proof}

\section{Rigidity and integrability of the curvature}\label{sec:integrability}

\subsection{Gauss map rigidity for complete immersions}\label{subsec:gauss-map}

\begin{theorem}[Gauss map rigidity]\label{thm:gauss-rigidity}
Let $X:\Sigma^2\to\R^3$ be a complete connected oriented smooth
Willmore immersion without boundary. Suppose that its Gauss image lies
in an open hemisphere, so that for some unit vector $e$ and
the chosen unit normal $\boldsymbol{\nu}$,
\begin{equation}\label{eq:open-hemisphere}
w=\langle\boldsymbol{\nu},e\rangle>0.
\end{equation}
If at least one of the following conditions holds, then $X(\Sigma)$
is an affine plane and $X$ is an embedding.
\begin{enumerate}
\item[(i)] There is a $\delta>0$ such that $w\ge\delta$ on $\Sigma$.
\item[(ii)] There is an exhaustion of $\Sigma$ by relatively compact domains
$U_j\subset U_{j+1}$ with nonempty boundary such that, for each $j$, either
$H\ge0$ on $\partial U_j$ or $H\le0$ on $\partial U_j$.
\item[(iii)] For some $p_0\in\Sigma$, the intrinsic balls
$D_R=B_R^g(p_0)$ satisfy
\begin{equation}\label{eq:hemisphere-growth}
 \liminf_{R\to\infty}\frac1R\min_{\sigma\in\{+,-\}}
 \int_{D_{2R}\setminus D_R}H_\sigma^2\,d\mu_g=0 .
\end{equation}
\item[(iv)] $K\ge0$ on $\Sigma$.
\end{enumerate}
In part~(ii) it suffices that $w\ge0$ on $\Sigma$.
\end{theorem}

\begin{proof}[Proof of Theorem~\ref{thm:gauss-rigidity}]
\emph{(i).} Lemma~\ref{lem:global-graph} gives an entire graph with
bounded slope. Letting $R\to\infty$ in \eqref{eq:disk-bound} gives
$D^2u=0$.

\smallskip
\noindent\emph{(ii).} We allow $w\ge0$. If $H\ge0$ on $\partial U_j$,
any component of $\{H<0\}$ meeting $U_j$ lies in $U_j$. Its closure
is compact and its boundary nonempty, contrary to
Lemma~\ref{lem:nodal-domain}. The same argument applies with the signs
reversed. Passing to a subsequence with fixed sign gives a global sign
for $H$.

The surface is noncompact. Otherwise, taking $e=e_3$, we get
$\int_\Sigma w\,d\mu_g=\int_\Sigma dX^1\wedge dX^2=0$ and hence
$w=0$, impossible at a maximum of $z$. If $H\not\equiv0$, the strong minimum principle gives $|H|>0$.
The argument following \eqref{eq:intrinsic-area-bound} would then
give a plane. Thus $H=0$
and $Lw=0$. The same argument applies if $w>0$. If $w$ vanishes
somewhere, then $w=0$ everywhere, so $|\nabla_g z|_g=1$ and
$S\nabla_g z=0$. Since $\tr S=0$ we have $S=0$. In each case apply
Lemma~\ref{lem:global-graph} with the constant normal as direction.

\smallskip
\noindent\emph{(iii).} Suppose the image is nonplanar.
By (ii) $H$ changes sign. Let $D$ be any nodal domain and
choose a point of $\partial D$. If it is a critical zero, one of
the sectors described in the proof of Lemma~\ref{lem:measure}
lies in $D$. In either case $\partial D$ contains a regular
nodal arc. Since $w>0$, we have $\int_\Sigma w\,d\mathfrak m_D>0$.
For any $p_0\in\Sigma$ the distance $r=d_g(p_0,\cdot)$ is
$1$-Lipschitz and proper by completeness. Since $|z-z(p_0)|\le r$,
\eqref{eq:radial-flux} and \eqref{eq:nodal-green} give
Theorem~\ref{thm:immersions}(i).

Taking $D=\Omega_\sigma$ in \eqref{eq:radial-flux} gives, for both signs,
\[
 \liminf_{R\to\infty}\frac1R
 \int_{D_{2R}\setminus D_R}H_\sigma^2\,d\mu_g
 \ge \tfrac12\int_\Sigma w\,d\mathfrak m>0 .
\]
This contradicts \eqref{eq:hemisphere-growth}.

\smallskip
\noindent\emph{(iv).} If $K\ge0$ and $K>0$ somewhere, Sacksteder's
theorem \cite{Sac} gives a convex embedding. With the inward normal,
$A\ge0$ by comparison with the supporting tangent planes. Thus $H$
has one sign, and (ii) excludes this case. If $K\equiv0$, lift the
immersion to the complete simply connected Riemannian cover.
By \cite[Theorem~1.1]{Wu} the lift is planar or its Gauss image is
a great semicircle. The generating curve in the latter case has
periodic normal, so both antipodal endpoints are attained.
This contradicts $w>0$. The original immersion therefore has constant normal,
and Lemma~\ref{lem:global-graph} applies.
\end{proof}

The restriction to an open hemisphere in (iv) is necessary. The
nonplanar cylinders in \cite[Theorem~1.1]{Wu} have $K=0$ and their
Gauss images are closed great semicircles.

\begin{corollary}[Intrinsic curvature growth]\label{cor:intrinsic-trace}
Let $X\colon\Sigma^2\to\R^3$ be a complete connected oriented
smooth Willmore immersion without boundary and suppose $w>0$.
If its image is nonplanar, then for every $p_0\in\Sigma$ there is
$c>0$ such that
\begin{equation}\label{eq:intrinsic-trace}
 \int_{D_R}|A^\circ|_g^2\,d\mu_g\ge cR
 \qquad\text{for all sufficiently large }R .
\end{equation}
In particular, $A^\circ\in L^p(\Sigma,d\mu_g)$ for some $2\le p\le3$
implies planarity.
\end{corollary}

\begin{proof}
The surface is noncompact since its projection onto $e^\perp$
is a local diffeomorphism. Take the cutoff $\xi$ in
\eqref{eq:intrinsic-area-bound}.
Using $4K=H^2-2|A^\circ|_g^2$ and $\xi\ge1/2$ on $D_{R/2}$, we get
\begin{equation}\label{eq:area-trace}
 \frac18\int_{D_{R/2}}H^2\,d\mu_g+\frac{4|D_R|}{R^2}
 \le 4\pi+ I(R),\qquad
 I(R)=\int_{D_R}|A^\circ|_g^2\,d\mu_g .
\end{equation}
For a nonplanar immersion Theorem~\ref{thm:gauss-rigidity}(iii)
applied at radius $R/4$
bounds the first term below by $cR$ for large $R$.
This proves \eqref{eq:intrinsic-trace} after decreasing $c$.

If $A^\circ\in L^p$, $2\le p\le3$, H\"older's inequality and
\eqref{eq:area-trace} give, for each fixed $s<R$,
\[
 I(R)\le I(s)+C\|A^\circ\|_{L^p(\Sigma\setminus D_s)}^2
             \bigl(R^2(1+I(R))\bigr)^{1-2/p}.
\]
For a nonplanar immersion divide by $I(R)$ and use
$R^{2-4/p}I(R)^{-2/p}\le C R^{2-6/p}\le C$ for large $R$.
Letting first $R$ and then $s$ tend to infinity gives a contradiction.
For later use, if $K_-=\max\{-K,0\}\in L^q$, $1\le q<\infty$,
then \eqref{eq:intrinsic-area-bound} gives
\[
 \frac{2|D_R|}{R^2}\le 2\pi+\|K_-\|_{L^q}|D_R|^{1-1/q},
 \qquad |D_R|=O(R^{2q}).
\]
\end{proof}

\begin{theorem}[A closed hemisphere]\label{thm:closed}
Let $X\colon\Sigma^2\to\R^3$ be a complete connected oriented
smooth Willmore immersion without boundary with $w\ge0$. If
$K_-\in L^1(\Sigma)$ and for some $p_0\in\Sigma$
\begin{equation}\label{eq:closed-annuli}
 \liminf_{R\to\infty}\int_{D_{2R}\setminus D_R}H^2\,d\mu_g=0,
 \qquad D_R=B_R^g(p_0),
\end{equation}
then $X$ is an embedding onto a plane. This holds in particular if
$A^\circ\in L^2(\Sigma)$.
\end{theorem}

\begin{proof}
Take $e=e_3$. As in the proof of Theorem~\ref{thm:gauss-rigidity}(ii),
$\Sigma$ is noncompact.
Apply B\'erard and Castillon \cite[Theorem~1.1]{BC} with $a=1$
and $W=-K$. The operator is $-\Delta_g$ and $W_+=K_-\in L^1$.
Thus $\Sigma$ has finite topology, $|D_R|=O(R^2)$ and
\[
 K\in L^1,\qquad \int_\Sigma K\,d\mu_g\le2\pi\chi(\Sigma)
\]
with $|D_R|=o(R^2)$ in case of equality.

Choose $R_j\to\infty$ as in \eqref{eq:closed-annuli} and write
$U_j=D_{2R_j}\setminus\overline D_{R_j}$. Then
\[
 \int_{U_j}|A|_g^2\,d\mu_g
 \le\int_{U_j}(H^2+2K_-)\,d\mu_g\longrightarrow0 .
\]

We claim that $\Sigma$ is homeomorphic to the plane. Choose smooth
cutoffs $\eta_j$ supported in $D_{2R_j}$, equal to one on $D_{R_j}$,
with $0\le\eta_j\le1$ and $|\nabla_g\eta_j|_g\le C/R_j$.
These follow by smoothing a distance cutoff constant near both radii.
The area form of $S^2$ has a bounded primitive on a neighborhood of
the closed upper hemisphere (see the proof of
Proposition~\ref{prop:trace-lp}). Hence
\[
 \left|\int_\Sigma\eta_j K\,d\mu_g\right|
 \le C\int_{U_j}|A|_g|\nabla_g\eta_j|_g\,d\mu_g
 \le C\left(\int_{U_j}|A|_g^2\,d\mu_g\right)^{1/2}=o(1).
\]
Letting $j\to\infty$ gives $\int_\Sigma K\,d\mu_g=0$, hence
$\chi(\Sigma)\ge0$.

To exclude $\chi(\Sigma)=0$, take $y_j$ at distance $3R_j/2$ from $p_0$.
On $B^g_{R_j/4}(y_j)\subset U_j$ the Michael--Simon inequality
\cite{MS} gives, for compactly supported Lipschitz $f$,
\[
 \|f\|_2\le C\int_\Sigma|\nabla_g f|_g\,d\mu_g
            +C\|H\|_{L^2(U_j)}\|f\|_2 .
\]
Absorb the last term for large $j$. For $V(t)=|B^g_t(y_j)|$,
approximation of the characteristic function by distance cutoffs
gives $\sqrt{V(t)}\le C V'(t)$ for almost every $0<t<R_j/4$.
Integration yields $|D_{2R_j}|\ge V(R_j/4)\ge cR_j^2$.
Thus $\chi(\Sigma)>0$. As $\Sigma$ is orientable, noncompact and
of finite topology, it has genus zero and one end.

Suppose the immersion is nonplanar. Then $H$ changes sign by
Theorem~\ref{thm:gauss-rigidity}(ii). Put $c=z(p_0)$ and take
$D=\Omega_+$ in \eqref{eq:one-sided-square}, with the intrinsic cutoff
of \eqref{eq:radial-flux} at $R=R_j$ and $\lambda=R_j$.
Since $(q_c)_-\le R_j |H|$ on $D_{2R_j}$ we get
\[
 \int_{D_{R_j}\cap\Omega_+}
 \frac{|T|_g^2}{(|H|+(q_c)_+/R_j)^2}\,d\mu_g
 \le 4\int_{U_j}H^2\,d\mu_g\longrightarrow0 .
\]
Fatou's lemma gives $T=0$ on $\Omega_+$. On any one component $q_c/H$ is
constant, so $q_b=0$ there for a suitable $b$. Since $Lq_b=0$
and $L$ is elliptic with smooth coefficients, Aronszajn's unique
continuation theorem \cite{Ar} gives $q_b=0$ on all of $\Sigma$.
Since $w=(b-z)H/2$ and $w\ge0$, the boundary argument in
Lemma~\ref{lem:nodal-domain} shows that the nodal set lies in $\{z=b\}$
and consists of regular curves along which $A=0$. Each maps onto a
straight line, since it is closed in the complete surface and hence
complete in its induced metric.

We show that the normals on all these lines agree. By coarea and the
estimate for $\int_{U_j}|A|_g|\nabla_g\eta_j|_g\,d\mu_g$ there are
regular values $t_j\in(0,1)$ with
$\int_{\{\eta_j=t_j\}}|A|_g\,ds_g=o(1)$. Since $\Sigma$ is a
topological plane, the component of $\{\eta_j>t_j\}$ containing
$D_{R_j}$ has an outer boundary curve $\Gamma_j$ enclosing $D_{R_j}$.
Each fixed nodal curve meets $\Gamma_j$ for all large $j$ since its
image is unbounded. For any two such curves the difference of their
normals is therefore bounded by $\int_{\Gamma_j}|A|_g\,ds_g=o(1)$.

Take their common normal $e'$ as translation direction. Then
$w'=\langle\boldsymbol{\nu},e'\rangle=1$ on $\{H=0\}$, and
$\int_{D_{2R}}(w'_-)^2\,d\mu_g=O(R^2)=o(R^3)$. Applying \eqref{eq:radial-flux}
with $D=\Omega_+$ and $r=d_g(p_0,\cdot)$ gives a strictly positive lower bound for
$R^{-1}\int_{D_{2R}\setminus D_R}H^2\,d\mu_g$ for all large $R$,
contrary to \eqref{eq:closed-annuli}. Hence the normal is constant
and Lemma~\ref{lem:global-graph} applies.

Finally $A^\circ\in L^2$ gives $K_-\in L^1$ and
$H\in L^2$ by $K_-\le |A^\circ|_g^2/2$ and \eqref{eq:area-trace}.
The latter estimate uses only completeness and noncompactness.
\end{proof}

Part~(ii) of Theorem~\ref{thm:immersions} now follows from
Corollary~\ref{cor:intrinsic-trace} and Lemma~\ref{lem:global-graph}
applied with the constant normal as direction. Part~(iii) is the
last assertion of Theorem~\ref{thm:closed}.

\begin{remark}
For a nonplanar immersion as in Theorem~\ref{thm:closed} with
only the closed hemisphere assumption, $-\Delta_g-\lambda|A^\circ|_g^2$
has infinite index on $C_c^\infty(\Sigma)$ for every $\lambda>1/8$.
Indeed, finite index would give a compactly supported $P\in L^1$
by \cite[Proposition~4.1]{BC} such that
\[
 0\le -\Delta_g-\lambda|A^\circ|_g^2+P
 =-\Delta_g+2\lambda K+P-\lambda H^2/2 .
\]
Since $2\lambda>1/4$ and $(P-\lambda H^2/2)_+\le P_+$,
\cite[Theorem~1.1]{BC} gives quadratic area growth.
Testing with $\eta_{1,R}$ for the intrinsic distance and using
\eqref{eq:weighted-log-cutoff} yields $\lambda\int_\Sigma
|A^\circ|_g^2\,d\mu_g\le\int_\Sigma P_+\,d\mu_g$,
contrary to Theorem~\ref{thm:closed}. For $\lambda=1$ this
concerns the scalar equation for $H$. The Willmore second variation
involves a fourth-order operator.
\end{remark}

\subsection{The trace-free second fundamental form}
\begin{proposition}[Control by the trace-free second fundamental form]
\label{prop:trace-lp}
Let $X$ be a smooth oriented Willmore immersion without boundary.
Suppose the Gauss image omits a spherical disk of radius $0<\gamma<\pi$.
Let $D$ be a union of nodal domains of one sign and put $h=|H|$.
For $3<p<\infty$ and every nonnegative compactly supported Lipschitz
function $\eta$,
\begin{equation}\label{eq:tracefree-mixed-estimate}
\begin{split}
 \int_D\eta^p\bigl(h^p+h^{p-4}|\nabla_gH|_g^2\bigr)\,d\mu_g
 &\le C\int_D\eta^p h^{p-2}|A^\circ|_g^2\,d\mu_g
       +C\int_D|\nabla_g\eta|_g^p\,d\mu_g ,
\end{split}
\end{equation}
where $C=C(p,\gamma)$. We may also use $|A^\circ|_g^p$
in place of $h^{p-2}|A^\circ|_g^2$ on the right.
If the immersion is complete and connected and $A^\circ\in L^p(\Sigma)$,
then
\begin{equation}\label{eq:full-trace-lp}
 \int_\Sigma |A|_g^p\,d\mu_g
 \le C(p,\gamma)\int_\Sigma |A^\circ|_g^p\,d\mu_g .
\end{equation}
\end{proposition}

\begin{proof}
Rotate the omitted disk to the south pole. As in
\cite[proof of Proposition~1.3]{LS}, use the primitive
\[
 \alpha=\frac{y_1\,dy_2-y_2\,dy_1}{1+y_3},\qquad
 d\alpha=\omega_{S^2},\qquad
 |\alpha|^2=\frac{1-y_3}{1+y_3}\le\cot^2(\gamma/2)
\]
on the complement of the disk. Since
$\boldsymbol{\nu}^*\omega_{S^2}=K\,d\mu_g$ and
$|\boldsymbol{\nu}^*\alpha|_g\le\cot(\gamma/2)|A|_g$,
Stokes' theorem gives, for $f\in C_c^\infty(\Sigma)$,
\[
 \left|\int_\Sigma f^2 K\,d\mu_g\right|
 \le 2\cot(\gamma/2)\int_\Sigma |f|\,|A|_g|\nabla_g f|_g\,d\mu_g .
\]
Using $|A|_g^2=2|A^\circ|_g^2+2K$ and Young's inequality we get
\begin{equation}\label{eq:gauss-test}
 \int_\Sigma f^2|A|_g^2\,d\mu_g
 \le 4\int_\Sigma f^2|A^\circ|_g^2\,d\mu_g
       +16\cot^2(\gamma/2)\int_\Sigma|\nabla_g f|_g^2\,d\mu_g .
\end{equation}
Since $|A|_g^2=H^2-2K$, we may replace $4|A^\circ|_g^2$ by
$2H^2$ on the right. Both estimates hold for compactly supported
$f\in W^{1,2}$ by approximation.

On $D$ we have $-\Delta_g h=|A^\circ|_g^2h$. Test with
$\eta^p(h^{p-3}-\varepsilon^{p-3})_+$, whose support in $D$ is
compact. Estimating the cross term by Young's inequality and letting
$\varepsilon\downarrow0$ gives
\[
 \int_D\eta^p h^{p-4}|\nabla_gh|_g^2\,d\mu_g
 \le C_p\int_D\bigl(\eta^p h^{p-2}|A^\circ|_g^2
             +(\eta h)^{p-2}|\nabla_g\eta|_g^2\bigr)\,d\mu_g .
\]
Here we used $p-3>0$. This estimate also shows that
$f=\eta^{p/2}h^{(p-2)/2}$ on $D$, extended by zero, belongs to
$W^{1,2}$. To see this, replace $h^{(p-2)/2}$ by
$(h^{(p-2)/2}-\varepsilon^{(p-2)/2})_+$ and pass to the limit.
Apply \eqref{eq:gauss-test} to $f$ and use $h^2\le2|A|_g^2$.
Absorbing $(\eta h)^{p-2}|\nabla_g\eta|_g^2$ by Young's inequality
proves \eqref{eq:tracefree-mixed-estimate}. A second application of
Young's inequality gives the assertion with $|A^\circ|_g^p$.

For \eqref{eq:full-trace-lp} it remains to remove the cutoff.
On a noncompact complete surface, $K_-\le |A^\circ|_g^2/2$ gives
$K_-\in L^{p/2}$. The area estimate in the proof of
Corollary~\ref{cor:intrinsic-trace}, which uses no restriction on
the Gauss map, gives $|D_R|=O(R^p)$.
By \eqref{eq:weighted-log-cutoff} with $s=p$, $F=1$ and $r$
the intrinsic distance, $\|\nabla_g\eta_{1,R}\|_p\to0$.
Let $R\to\infty$ in the estimate with $|A^\circ|_g^p$ on the right,
using Fatou's lemma on the left.
On a compact surface take $\eta=1$. Sum the estimates for
$\Omega_+$ and $\Omega_-$ and use $|A|_g^2=|A^\circ|_g^2+H^2/2$.
\end{proof}

On a nonplanar entire Willmore graph let $D$ be a nodal domain
with $|\mathcal A_R\cap D|=O(R^2)$. Then for $p>3$,
\[
 \int_{\mathcal A_R\cap D}|A^\circ|_g^p\,d\mu_g\ge c_{D,p}R^{2-p/2}
 \qquad\text{for all sufficiently large }R .
\]
Indeed, choose a cutoff in $\mathcal A_R$ equal to one on
$V_R=\{5R/4<\rho<7R/4\}$ with gradient bounded by $C/R$.
Apply \eqref{eq:sublevel-test} with $\lambda=1+|b|+2R$ to a second cutoff
decreasing from one to zero across $V_R$, where $b>\inf_D\tau$ is fixed.
Thus $\int_{V_R\cap D}H^2\,d\mu_g\ge c_D R$.
H\"older's inequality and Proposition~\ref{prop:trace-lp} give
\[
 c_{D,p} R^{2-p/2}\le\int_{V_R\cap D}|H|^p\,d\mu_g
 \le C_p\int_{\mathcal A_R\cap D}|A^\circ|_g^p\,d\mu_g+C_{D,p}R^{2-p}.
\]
Since $2-p<2-p/2$, the last term can be absorbed for large $R$.

\subsection{One sign of the mean curvature}

We say that the graph has quadratic area growth if
\begin{equation}\label{eq:quadratic-area}
 |\Sigma_R|\le\Lambda R^2\qquad(R\ge R_0).
\end{equation}
For either sign $\sigma$ and $a<b$ an entire graph satisfies
\begin{equation}\label{eq:graph-calibration}
 |\Sigma_{2R}\cap\{a<\sigma u<b\}|\le16\pi R^2+
 (b-a)\int_{B_{2R}\cap\{\sigma u<b\}} H_\sigma\circ X\,dx .
\end{equation}
We apply the calibration argument of \cite[Proposition~2.1]{CL}
and \cite[Lemma~2.1]{LS} in the slab $a<\sigma u<b$, retaining
only $H_\sigma$ in the upper bound.
After reflection take $\sigma=1$. Cut $B_{2R}^3$ by the planes
of height $a$ and $b$. The boundary area of the part between the
planes is at most $16\pi R^2$, since each removed cap has at least
the area of its base disk. In the portion above the graph integrate
$\operatorname{div}N=-H\circ X$, where $N(x,s)=(-Du(x),1)/v(x)$.
Writing $V$ for this portion of the ball and using the outward
normal $-N$ along the graph, we get
\[
 |\Sigma_{2R}\cap\{a<u<b\}|\le16\pi R^2+\int_V H_+(X(x))\,dx\,ds .
\]
Each vertical section of $V$ has length at most
$(b-a)\mathbf1_{\{u<b\}}$. This proves
\eqref{eq:graph-calibration} for transverse intersections.
Approximate the open ball and the open height interval from within
by regular choices, using Sard's theorem first for the radius and
then for the heights on the graph and its intersection with the sphere.

\begin{corollary}[One-sided decay of mean curvature]\label{cor:mean-decay}
An entire Willmore graph is a plane if for one sign $\sigma$ and every
$b\in\R$ we have $H_\sigma=o(\rho^{-2/3})$ at infinity on
$\{\sigma u<b\}$. In particular, boundedness of $\rho|A|_g$ outside a
compact set suffices. Under \eqref{eq:quadratic-area} the exponent
$2/3$ may be replaced by $1/2$.
\end{corollary}
\begin{proof}
Suppose the graph is nonplanar. Choose a nodal domain $D$ of sign
$\sigma$ and fix $b>\max\{0,\inf_D \tau\}$. Since $\rho(X(x))\ge|x|$,
the base integral in \eqref{eq:graph-calibration} is bounded by
$C_b\int_0^{2R}s^{1/3}\,ds=O_b(R^{4/3})$. With $a=-2R$ this gives
\[
 E_{\sigma,b}(R)\le
 |\Sigma_{2R}\cap\{\sigma u<b\}|
 \sup_{\mathcal A_R\cap\{\sigma u<b\}}H_\sigma^2
 =O_b(R^{7/3})\,o(R^{-4/3})=o(R).
\]
Under \eqref{eq:quadratic-area} the product is $O(R^2)\,o(R^{-1})$.
Both contradict \eqref{eq:restricted-growth} since $h_{\sigma,R}\le2R$.
If $\rho|A|_g$ is bounded near infinity then $|H|\le\sqrt2|A|_g$
gives the first decay assumption.
\end{proof}

\begin{corollary}[One-sided integrability]\label{cor:integrability}
Let $\Sigma$ be an entire Willmore graph. Suppose that for one sign
$\sigma$ and some $2\le p\le\infty$ we have
\[
 H_\sigma\in L^p(\{\sigma u<b\},d\mu_g)\quad\text{for every }b\in\R .
\]
If $p<\infty$ and $h_{\sigma,R}=O(R^\alpha)$ for some
$0\le\alpha\le1$, then $u$ is affine in either of the following cases.
\begin{enumerate}
 \item[(i)] $\alpha p(p-1)\le3p-2$.
 \item[(ii)] The area bound \eqref{eq:quadratic-area} holds and $\alpha p\le4$.
\end{enumerate}
For $\alpha<1$ the conclusion in either case is constancy.
If $\sigma u$ is bounded below, then $u$ is constant for every
$2\le p\le\infty$, with no area hypothesis.
\end{corollary}

\begin{proof}
Suppose first that $\sigma u$ is bounded below and $p=\infty$.
If the graph were nonplanar we could fix $D\subset\Omega_\sigma$
and $b>\inf_D\tau$ as in Lemma~\ref{lem:sublevel}. Taking
$a<\min\{b,\inf\sigma u\}$ in \eqref{eq:graph-calibration} gives
$|\Sigma_{2R}\cap\{\sigma u<b\}|=O_b(R^2)$. Thus $E_{\sigma,b}(R)=O_b(R^2)$.
Fix $R_b\ge1$ with $K_b\subset\Sigma_{R_b}$. In
\eqref{eq:weighted-log-cutoff} take $r=\rho/R_b$, $s=2$ and
$F=\mathbf1_{\{\sigma u<b\}}H_\sigma^2$. Then $\eta_{1,R}=1$ on $K_b$.
Since $b-\sigma u$ is bounded on $D\cap\{\tau<b\}$, we obtain from
\eqref{eq:sublevel-test} with $\lambda=1$
\[
 0<c_b\le C_b\int_\Sigma F|\nabla_g\eta_{1,R}|_g^2\,d\mu_g
       =O_b(1/\log R),
\]
a contradiction. For finite $p$ and $\sigma u$ bounded below we can
take $\alpha=0$ in (i).

Let $p<\infty$ and suppose the graph is nonplanar. Fix a nodal domain $D\subset\Omega_\sigma$
and $b>\max\{0,\inf_D \tau\}$ as in \eqref{eq:restricted-growth}.
Write $V_b(R)=|\Sigma_{2R}\cap\{\sigma u<b\}|$. H\"older's inequality gives
\begin{equation}\label{eq:lp-annulus}
 c_{D,b}R^{2-\alpha}\le E_{\sigma,b}(R)
 \le V_b(R)^{1-2/p}
       \left(\int_{\mathcal A_R\cap\{\sigma u<b\}}H_\sigma^p\,d\mu_g\right)^{2/p}.
\end{equation}
The last factor tends to zero since $b$ is fixed. Under (ii) we have
$V_b(R)^{1-2/p}=O(R^{2-4/p})=O(R^{2-\alpha})$, a contradiction.
For (i), use \eqref{eq:graph-calibration} with $a=-1-h_{\sigma,R}$.
Since $dx\le d\mu_g$ in graph coordinates,
\[
 \int_{B_{2R}\cap\{\sigma u<b\}}H_\sigma\circ X\,dx
 \le (4\pi R^2)^{1-1/p}\|H_\sigma\|_{L^p(\{\sigma u<b\},d\mu_g)} .
\]
Hence $V_b(R)\le C_b(R^2+R^{2+\alpha-2/p})$ and
\[
 R^{\alpha-2}V_b(R)^{1-2/p}
 \le C_b\left(R^{\alpha-4/p}
       +R^{\,2(\alpha p(p-1)-3p+2)/p^2}\right).
\]
Both powers are nonpositive by (i), since $3p-2\le4(p-1)$ for
$p\ge2$. This again contradicts \eqref{eq:lp-annulus}, including equality
in (i). For every nonconstant affine function $h_{\sigma,R}$ grows
linearly for both signs.
\end{proof}

\begin{proof}[Proof of Theorem~\ref{thm:integrability}]
Since $h_{\sigma,R}\le2R$, we may take $\alpha=1$ in
Corollary~\ref{cor:integrability}. For $p\ge2$ the inequality
$p(p-1)\le3p-2$ is equivalent to $p\le2+\sqrt2$.
Under \eqref{eq:quadratic-area} part (ii) gives the range $2\le p\le4$.
This proves both assertions for $H_\sigma$.

If $A^\circ\in L^p$ with $2\le p\le3$, use
Corollary~\ref{cor:intrinsic-trace}. For $p>3$ the Gauss map omits
the open lower hemisphere, so Proposition~\ref{prop:trace-lp} with
$\gamma=\pi/2$ gives $H\in L^p$. The first part of the proof applies.
\end{proof}

\end{document}